\documentclass[11pt,reqno,a4paper]{amsart}
\usepackage[T1]{fontenc}
\usepackage[utf8]{inputenc}
\usepackage{lmodern,amsmath,amssymb,mathtools,microtype}
\usepackage[a4paper,textwidth=172mm,textheight=266mm,centering,headsep=6mm]{geometry}
\usepackage{tikz}
\usetikzlibrary{arrows.meta}
\definecolor{ink}{RGB}{26,48,62}
\definecolor{sea}{RGB}{0,100,107}
\definecolor{clay}{RGB}{154,66,34}
\usepackage[colorlinks=true,linkcolor=black,citecolor=black,urlcolor=black,
  pdftitle={A criterion for virtual freeness in Thompson's group V},
  pdfauthor={Daniele D'Angeli and Emanuele Rodaro}]{hyperref}
\usepackage{bookmark}
\allowdisplaybreaks[1]
\newtheorem{theorem}{Theorem}[section]
\newtheorem{lemma}[theorem]{Lemma}
\newtheorem{proposition}[theorem]{Proposition}
\newtheorem{corollary}[theorem]{Corollary}
\newtheorem{mainthm}{Theorem}

\newtheorem{maincor}[mainthm]{Corollary}
\numberwithin{equation}{section}
\DeclareMathOperator{\Fix}{Fix}
\DeclareMathOperator{\Per}{Per}
\DeclareMathOperator{\WP}{WP}
\DeclareMathOperator{\Mov}{Mov}
\DeclareMathOperator{\Int}{int}
\newcommand{\C}{\mathcal C}
\newcommand{\Z}{\mathbb Z}
\newcommand{\N}{\mathbb N}
\newcommand{\one}{\{1\}}
\newcommand{\bx}{\mathbf x}
\newcommand{\bu}{\mathbf u}
\newcommand{\bq}{\mathbf q}
\usetikzlibrary{decorations.pathreplacing}
\newcommand{\arxiv}[1]{\href{https://arxiv.org/abs/#1}{arXiv:#1}}
\tikzset{pt/.style={circle,fill=ink,inner sep=1.6pt},
  arr/.style={-{Stealth[length=2mm,width=1.5mm]},shorten >=1.6pt,shorten <=1.6pt},
  edge/.style={draw=ink,line width=.75pt},fig/.style={font=\small,line cap=round,line join=round}}
\makeatletter
\renewcommand{\@settitle}{\setlength{\topskip}{22pt}\begin{center}\Large\bfseries\@title\par\end{center}}
\makeatother
\title[Virtual freeness in Thompson's group \(V\)]{A criterion for virtual freeness in Thompson's group \(V\)}
\author[D. D'Angeli]{Daniele D'Angeli}
\address[Daniele D'Angeli]{Universit\`a Niccol\`o Cusano, Rome, Italy}
\email{daniele.dangeli@unicusano.it}
\author[E. Rodaro]{Emanuele Rodaro}
\address[Emanuele Rodaro]{Dipartimento di Matematica, Politecnico di Milano, Milan, Italy}
\email{emanuele.rodaro@polimi.it}
\date{}
\AtBeginDocument{\begingroup\footnotesize\fontencoding{OT1}\selectfont\endgroup}
\begin{document}
\begin{abstract}
We prove that a finitely generated subgroup \(G\) of Thompson's group
\(V\) is virtually free if and only if it contains neither \(\Z^2\)
nor an infinite torsion subgroup. An equivalent condition is that every
abelian subgroup of \(G\) be virtually cyclic. It follows that a
word-hyperbolic group embeds in \(V\) precisely
when it is virtually free. In particular, the fundamental group of a
closed hyperbolic surface does not embed in \(V\). We also prove that
every non-abelian free subgroup of \(V\), of any rank, has a free
orbit on the Cantor space. Our results on free subgroups imply that
every finitely generated acylindrically hyperbolic subgroup of \(V\)
is virtually free.
\end{abstract}
\maketitle
\vspace{-9pt}

\section{Introduction}

Matte Bon and Triestino \cite{MBT} proved that a finitely generated
subgroup of Thompson's group \(T\) is virtually free whenever it
contains no copy of \(\Z^2\). The same statement fails for Thompson's
group \(V\). Indeed, \(V\) contains the lamplighter group
\(C_2\wr\Z\) \cite[Remark~1.2]{MBT}, which contains no \(\Z^2\) but
has an infinite torsion subgroup and is not virtually free
(Section~\ref{sec:lamp}). We show that excluding infinite torsion
subgroups suffices to recover the result for \(V\). We also obtain
a criterion in terms of the action on the Cantor space
\(\C=\{0,1\}^{\N}\).

\begin{mainthm}\label{thm:A}
Let \(G\le V\) be finitely generated. The following conditions are equivalent.
\begin{enumerate}
\item[\textup{(i)}] \(G\) is virtually free.
\item[\textup{(ii)}] \(G\) contains neither a copy of \(\Z^2\) nor an infinite torsion subgroup.
\item[\textup{(iii)}] Some point of \(\C\) has finite stabiliser in \(G\).
\end{enumerate}
\end{mainthm}

Both obstructions in \textup{(ii)} can be detected in abelian subgroups.
In fact, \(G\) is virtually free if and only if every abelian subgroup
of \(G\) is virtually cyclic (Corollary~\ref{cor:abelian}).

We first apply Theorem~\ref{thm:A} to the word problem of a
context-free transition group \cite{DMPR}. By \cite[Theorem~A]{BDPR}
and, independently, \cite[Theorem~3]{Jaspars}, the context-free
transition groups are precisely the finitely generated subgroups
of \(V\), up to isomorphism. At each vertex of a context-free graph,
the words labelling closed walks form a context-free language.
The word problem of the transition group is the intersection of these
languages over all vertices. The following criterion determines when
this intersection is context-free.

\begin{corollary}\label{cor:cf}
Let \(G\) be a context-free transition group. Its word problem is
context-free if and only if \(G\) contains neither \(\Z^2\) nor an
infinite torsion subgroup.
\end{corollary}

For finitely generated torsion-free subgroups of \(V\), only one
obstruction in Theorem~\ref{thm:A} remains.

\begin{corollary}\label{cor:tf}
Every finitely generated torsion-free subgroup of \(V\) is free or
contains a copy of \(\Z^2\).\footnote{Z.~He~\cite{He} announced this corollary
as the second of two results. Only the abstract was available to us.
We plan to post a separate preprint on the other result shortly.}
\end{corollary}

Bennett and Bleak \cite[Theorem~1.1]{BB} proved that every finitely
generated virtually free group embeds in \(V\). For word-hyperbolic
groups Theorem~\ref{thm:A} gives the converse.

\begin{corollary}\label{cor:hyp}
A word-hyperbolic group embeds in \(V\) if and only if it is virtually free.
\end{corollary}

The fundamental group of a closed hyperbolic surface is word-hyperbolic
but not virtually free. Thus Corollary~\ref{cor:hyp} answers a question
of Bleak, Matucci and Neunh\"offer \cite[Question~7]{BMN}.

\begin{corollary}\label{cor:surface}
If \(\Sigma\) is a closed hyperbolic surface, then
\(\pi_1(\Sigma)\) does not embed in \(V\).
\end{corollary}

These surface groups do embed in the Brin--Thompson group \(2V\)
\cite[\S4]{Salo}. In Section~\ref{sec:surface} we recall how to obtain
the embedding in the non-orientable case using the orientable double cover.

Condition \textup{(iii)} of Theorem~\ref{thm:A} concerns the action
of a given subgroup \(G\le V\) on \(\C\). If a point has trivial
stabiliser, its orbit is \emph{free} and the labelled Schreier graph
of the orbit is the Cayley graph of \(G\). If \(G\) is finitely generated
and free, \(\textup{(i)}\Rightarrow\textup{(iii)}\) gives such an orbit,
since \(G\) is torsion-free.

For an arbitrary subgroup of \(V\), faithfulness on \(\C\) alone
does not guarantee a free orbit. Indeed, the action may have a
non-trivial kernel on each orbit (Section~\ref{sec:lamp}).
For a non-abelian free subgroup of arbitrary rank, however, every
non-empty closed invariant set on which the group acts faithfully
contains a free orbit. We first consider the case of a minimal action.

\begin{mainthm}\label{thm:B}
Let \(F\le V\) be a non-abelian free group of arbitrary rank.
If \(F\) acts minimally and faithfully on a non-empty closed invariant
set \(Y\subseteq\C\), then the action on \(Y\) is topologically free.
\end{mainthm}

To obtain a free orbit in a closed invariant set \(X\) on which \(F\)
acts faithfully, we need a minimal subset on which the action is
still faithful. The next corollary provides such a subset.

\begin{maincor}\label{cor:C}
Let \(F\le V\) be a non-abelian free group of arbitrary rank. Every
non-empty closed invariant set \(X\subseteq\C\) on which \(F\) acts
faithfully contains a minimal invariant Cantor set \(Y\) on which \(F\)
still acts faithfully. On each such \(Y\) all point stabilisers are
cyclic and at most countably many points have non-trivial stabiliser.
In particular, \(X\) contains a free orbit. For any free basis of \(F\), the
labelled Schreier graph of this orbit is the corresponding Cayley tree.
\end{maincor}

A non-abelian free normal subgroup of a finitely generated group may
have infinite rank. Applying Corollary~\ref{cor:C} to such subgroups, we prove that
every finitely generated acylindrically hyperbolic subgroup of \(V\)
is virtually free (Corollary~\ref{cor:acyl}). Using Stallings' theorem
on ends, we deduce that every finitely generated subgroup of \(V\)
is virtually free or one-ended (Corollary~\ref{cor:ends}). For \(T\)
this was proved in
\cite[Corollary~1.3]{DEKK}.

For non-trivial finitely generated groups \(A,B\), the free product
\(A*B\) has more than one end. We show that it embeds in \(V\) if
and only if both factors are virtually free, answering a question
of Bleak and Salazar-D\'iaz \cite[\S1.6, Question~2]{BSD} for such
factors. Equivalently, \(A*B\) is a context-free transition group
if and only if both factors have context-free word problem.

These embedding criteria also bear on Lehnert's conjecture.
A finitely generated group is \emph{co-context-free} if the complement
of its word problem is context-free. In the formulation of
\cite[Conjecture~5]{BMN}, Lehnert's conjecture asserts that these are
precisely the finitely generated groups that embed in \(V\).
If the conjecture holds, we may therefore replace ``embeds in \(V\)''
by ``is co-context-free'' both in Corollary~\ref{cor:hyp} and in the
criterion for free products above.

We briefly outline the proof of Theorem~\ref{thm:A}.
In Section~\ref{sec:graphs} we prove
\(\textup{(iii)}\Rightarrow\textup{(i)}\). Starting from a point with
finite stabiliser, we use the context-free Schreier graph of \(V\)
on the eventually zero binary words to separate any \(n\)-vertex
subgraph of the Cayley graph of \(G\) into components of order at
most \(n/2\) by deleting a uniformly bounded number of vertices.
Virtual freeness follows from \cite[Theorem~1.2]{HMa}.
For \(\textup{(ii)}\Rightarrow\textup{(iii)}\), we first find a non-empty
finite set \(P\subseteq\C\) such that only finitely many elements
of \(G\) fix a neighbourhood of \(P\) pointwise
(Section~\ref{sec:poles}). In Section~\ref{sec:reduction} we minimise
\(|P|\) over all such sets. We prove that the minimum is one and
that we can choose a point with finite stabiliser.

\section{Preliminaries}\label{sec:prelim}

\subsection{Prefix substitutions and Schreier graphs}\label{sec:prefix}
We write actions on the right, with \(Ug=\{xg:x\in U\}\) for a set
\(U\) and \(G_x=\{g\in G:xg=x\}\) for the stabiliser of \(x\).
An action by homeomorphisms on a non-empty space is \emph{minimal}
if every orbit is dense. It is \emph{topologically free} if only
the identity fixes a non-empty open set pointwise. On invariant
subsets we use the relative topology.

For \(x\in\C=\{0,1\}^{\N}\) and \(n\ge0\), let \(x|_n\) denote
the prefix of \(x\) of length \(n\). The cylinders \([u]=\{u\eta:\eta\in\C\}\), for
\(u\in\{0,1\}^*\), form a clopen basis of \(\C\).
The distance between distinct words with longest common prefix
of length \(j\) is \(2^{-j}\).
For a non-empty finite word \(w\), write \(w^\infty=www\cdots\).
A word \(uw^\infty\) with \(u\in\{0,1\}^*\) is \emph{eventually periodic}.

An element \(f\) of \(V\) is given by finitely many prefix rules
\(u_i\mapsto v_i\), where both families of cylinders
\(([u_i])_i\) and \(([v_i])_i\) partition \(\C\). The rule at
\(x=u_i\eta\) replaces \(u_i\) by \(v_i\) and leaves the suffix
\(\eta\) unchanged, so \((u_i\eta)f=v_i\eta\).
These maps are homeomorphisms of \(\C\). Those for which the
correspondence \([u_i]\mapsto[v_i]\) preserves the cyclic order
induced by the lexicographic order form Thompson's group \(T\).

Different lists of rules may define the same element of \(V\).
For instance, replacing \(u\mapsto v\) by the two rules
\(u0\mapsto v0\) and \(u1\mapsto v1\) leaves the map unchanged,
since every infinite suffix starts with either \(0\) or \(1\).

For \(f\in V\) write \(\Fix(f)=\{x\in\C:xf=x\}\).
We recall how the prefix rules distinguish isolated fixed points
from points in the interior of \(\Fix(f)\).

\begin{lemma}\label{lem:fixed-cylinder}
Let \(f\in V\) and let \(u\mapsto v\) be the rule of \(f\) at
\(x\in\Fix(f)\). If \(u=v\), then \(f\) fixes \([u]\) pointwise.
Otherwise, one of \(f,f^{-1}\) has a rule \(q\mapsto qw\) at \(x\),
where \(w\) is non-empty, and \(x=qw^\infty\) is the unique fixed
point of \(f\) in \([q]\). In this case \(f\) has infinite order.

Consequently, \(\Int_{\C}\Fix(f)\) is a finite union of cylinders
and \(\Fix(f)\setminus\Int_{\C}\Fix(f)\) is a finite set of
eventually periodic words. If \(f\) has finite order,
each of its fixed points lies in a cylinder fixed pointwise by \(f\).
\end{lemma}
\begin{proof}
Write \(x=u\eta\). The rule leaves the suffix \(\eta\) unchanged,
so
\[
             u\eta=x=xf=(u\eta)f=v\eta .
\]
The case \(u=v\) follows directly from the rule. Otherwise \(u,v\)
are distinct prefixes of \(x\). Write the shorter one as \(q\)
and the longer as \(qw\), with \(w\) non-empty. Cancelling \(q\)
gives \(\eta=w\eta\), so \(x=qw^\infty\).
One of \(f,f^{-1}\), say \(a\), has the rule \(q\mapsto qw\).
As \([qw]\subseteq[q]\), iteration gives
\[
        [q]a^n=[qw^n]\subsetneq[q]\quad(n\ge1),\qquad
        \bigcap_{n\ge1}[qw^n]=\{x\}.
\]
No positive power of \(a\) is the identity. Moreover,
\(\Fix(f)=\Fix(a)\), and a point of \([q]\) fixed by \(a\)
belongs to every \([q]a^n\), so it must equal \(x\).

Each of the finitely many rules with distinct prefixes thus
contributes at most one fixed point, which is isolated in \(\Fix(f)\)
and eventually periodic. Since \(\C\) has no isolated points,
\(\Int_{\C}\Fix(f)\) is precisely the union of the cylinders
\([u]\) corresponding to rules \(u\mapsto u\).
\end{proof}

Let \(G=\langle S\rangle\) act on a set \(X\),
where \(S\) is a symmetric generating alphabet, finite unless otherwise
specified. We distinguish a letter from
its formal inverse even when they induce the same permutation.
The \emph{Schreier graph} \(\Lambda=\operatorname{Sch}(X,G;S)\)
has vertex set \(X\) and edges \(x\xrightarrow{s}xs\) for \(s\in S\).
Its connected components are the orbital graphs \(\Gamma_x\) on \(xG\).
We write \(x\xrightarrow{w}y\) for a walk labelled by \(w\in S^*\),
using \(w\) also for its value in \(G\), so \(y=xw\).
Distances and components refer to the underlying undirected graph.
The right regular action gives the Cayley graph of \(G\).
For each \(x\in X\), the map
\(g\mapsto xg\) takes the Cayley graph onto \(\Gamma_x\), preserving labels.
Since \(xg=xh\) if and only if \(gh^{-1}\in G_x\), it is an
isomorphism precisely when \(G_x=\one\).

Reading each letter from every vertex gives a permutation of \(X\).
These permutations generate the \emph{transition group}
\(\mathcal G(\Lambda)\), that is, the image of \(G\) in
\(\operatorname{Sym}(X)\) \cite[Definition~4.1]{DMPR}.

Let \(L(\Gamma_x,x)\) be the language of words in \(S^*\) labelling
closed walks at \(x\). If the action is faithful, a word represents
the identity if and only if it labels a closed walk at every vertex.
In this case the word problem of \(G\) with respect to \(S\) is
\[
  \WP(G,S)=\bigcap_{x\in X} L(\Gamma_x,x).
\]

\subsection{The lamplighter group}\label{sec:lamp}
We use the lamplighter group \(C_2\wr\Z\), where \(C_m\)
denotes the cyclic group of order \(m\), to illustrate two features
of the action on \(\C\). We first construct elements with disjoint
sets of moved points. We then exhibit an orbit \(xG\) on which
the action of \(G=C_2\wr\Z\) is faithful but not free, that is,
\(\bigcap_{y\in xG}G_y=\one\) and \(G_x\ne\one\).

Take \(s\in V\) with rules \(00\mapsto0,\ 01\mapsto10,\ 1\mapsto11\).
Let \(h\) interchange \(010\eta\) and \(011\eta\) for each \(\eta\in\C\)
and fix all other words. On \([01]\) the map \(h\) changes the
third bit and leaves every other bit unchanged. Thus \(h\) has
order two. The same holds for each conjugate
\(h_i=s^{-i}hs^i\), \(i\in\Z\). For \(x\in\C\) we have
\[
  xh_i\ne x\iff (xs^{-i})h\ne xs^{-i}\iff xs^{-i}\in[01].
\]
Now \(01\eta\xrightarrow{s}10\eta\xrightarrow{s}110\eta\), whereas
\(01\eta\xrightarrow{s^{-1}}001\eta\). Iterating the rules
\(1\mapsto11\) for \(s\) and \(0\mapsto00\) for \(s^{-1}\) gives
\[
 \{x\in\C:xh_i\ne x\}=[01]s^i=
 \begin{cases}
     [1^i0]     & \text{if }i>0,\\
     [0^{1-i}1] & \text{if }i\le0 .
 \end{cases}
\]
The cylinders \([01]s^i\) are pairwise disjoint and cover
\(\C\setminus\{0^\infty,1^\infty\}\), since the first change of
digit determines the cylinder. On each of them
only the corresponding \(h_i\) acts non-trivially. Thus the \(h_i\)
commute and no non-empty product of distinct \(h_i\) is trivial.
It follows that
\(L_0=\langle h_i:i\in\Z\rangle\cong\bigoplus_{i\in\Z} C_2\).
Every element of \(L_0\) preserves each cylinder \([01]s^i\), whereas
\(s^n\) sends it onto \([01]s^{i+n}\). Hence \(s\) has infinite order
and \(L_0\cap\langle s\rangle=\one\). Since \(s^{-1}h_i s=h_{i+1}\),
\(\langle s,h\rangle=L_0\rtimes\langle s\rangle\cong C_2\wr\Z\).
Any torsion-free subgroup \(K\) meets \(L_0\) trivially and hence
embeds in \(\langle s,h\rangle/L_0\cong\Z\). This excludes \(\Z^2\).
Moreover, distinct elements of \(L_0\) lie in distinct right cosets
of \(K\). Since \(L_0\) is infinite, no free subgroup has finite index.

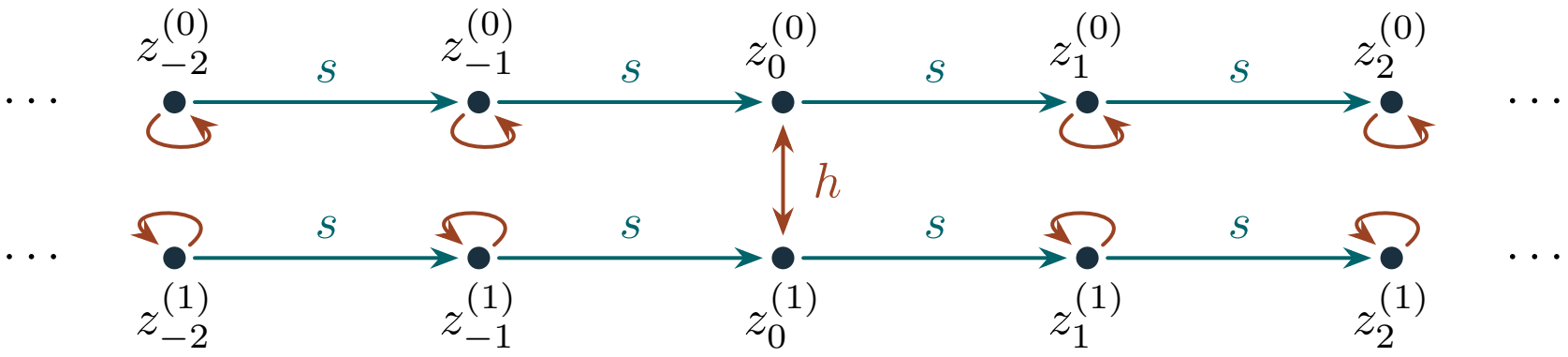
\begin{figure}[htbp]
\centering
\begin{tikzpicture}[fig,x=2.15cm,y=1cm]
  \foreach \j/\yo/\s in {0/0/above,1/-1.10/below}{
    \foreach \i in {-2,-1,0,1,2}{
      \node[pt] (v\j\i) at (\i,\yo) {};
      \node[\s=1pt] at (v\j\i) {\(z_{\i}^{(\j)}\)};
    }
    \foreach \i/\n in {-2/-1,-1/0,0/1,1/2}{
      \draw[edge,arr,sea] (v\j\i) -- node[above]{\(s\)}(v\j\n);
    }
    \node at (-2.47,\yo) {\(\cdots\)};
    \node at ( 2.47,\yo) {\(\cdots\)};
  }
  \draw[edge,clay,{Stealth[length=2mm]}-{Stealth[length=2mm]},shorten >=2pt,shorten <=2pt]
      (v00)--node[right=2pt]{\(h\)}(v10);
  \foreach \i in {-2,-1,1,2}{
    \draw[edge,arr,clay] (v0\i) to[out=-140,in=-40,looseness=5,
      min distance=5mm] (v0\i);
    \draw[edge,arr,clay] (v1\i) to[out=40,in=140,looseness=5,
      min distance=5mm] (v1\i);
  }
\end{tikzpicture}
\caption{An orbit of the lamplighter group. The loops are labelled
\(h\). We omit the edges labelled \(s^{-1}\) and \(h^{-1}\).
One can change rows only in column zero.}
\label{fig:lamp}
\end{figure}

We now describe an orbit on which the action is faithful.
Fix \(\eta\in\C\) and put \(z_i^{(j)}=(01j\eta)s^i\) for \(i\in\Z\)
and \(j\in\{0,1\}\). The prefix rules give
\[
 z_i^{(j)}s=z_{i+1}^{(j)},\qquad
 z_i^{(j)}h=
 \begin{cases}
    z_0^{(1-j)} & \text{if }i=0,\\
    z_i^{(j)} & \text{otherwise}.
 \end{cases}
\]
Thus the \(z_i^{(j)}\) form a single orbit, with Schreier graph
\(\Lambda_0\) as in Figure~\ref{fig:lamp}.

On this orbit \(h_i\) interchanges the two vertices in column \(i\)
and fixes all other vertices. Thus \(s^{-i}hs^i\) labels a closed
walk at \(z_k^{(j)}\) if and only if \(k\ne i\).
Now \(fs^n\), with \(f\in L_0\) and \(n\in\Z\), sends column \(i\)
to column \(i+n\). If it fixes every vertex, then \(n=0\) and
\(f=1\), since each non-empty product of distinct \(h_i\) swaps
the vertices in the corresponding columns. Thus the action is
faithful, although all but one of the \(h_i\) fix any given vertex.

\begin{samepage}
A faithful action on the whole of \(\C\) may even have a non-trivial
kernel on every orbit.
For \(i\in\{0,1\}\), let \(s_i\in V\) fix \([1-i]\) pointwise
and satisfy \((i\xi)s_i=i(\xi s)\) for every \(\xi\in\C\). The two elements have infinite
order and move disjoint sets of points, so
\(\langle s_0,s_1\rangle\cong\Z^2\). Each orbit lies in some \([i]\)
and is therefore fixed pointwise by \(s_{1-i}\).
\par\end{samepage}

\subsection{Context-free graphs and their transition groups}
An orbital graph \(\Gamma_x\) is \emph{context-free} if the language
\(L(\Gamma_x,x)\) is context-free.
The symmetric alphabet makes each orbital graph strongly connected,
and each letter labels exactly one outgoing edge at every vertex.
Thus the choice of the base vertex is immaterial by
\cite[Corollary~4.7]{CSW}. A \emph{context-free transition
group} is the transition group of a non-empty finite disjoint union
of such graphs over a common finite alphabet \cite[Definition~4.12]{DMPR}.

For example, the graph \(\Lambda_0\) in Figure~\ref{fig:lamp} is
context-free \cite[Figure~7]{DMPR}. The action on this orbit is
faithful, so \(\mathcal G(\Lambda_0)\cong C_2\wr\Z\).

In Lemma~\ref{lem:frontiers} we shall use the following
context-free orbital graph of \(V\) to construct a tree.
For any finite symmetric generating alphabet \(A\) of \(V\), consider
\[
  \mathcal D=\{u0^\infty:u\in\{0,1\}^*\},\qquad
  \Gamma=\operatorname{Sch}(\mathcal D,V;A).
\]
Prefix substitutions preserve \(\mathcal D\). For each \(u\in\{0,1\}^*\),
a permutation of the words of length \(|u|\) sending \(0^{|u|}\)
to \(u\) induces an element of \(V\) sending \(0^\infty\) to \(u0^\infty\).
Hence \(\Gamma=\Gamma_{0^\infty}\), which is context-free by
\cite[Proposition~2.1 and Remark~2.4]{BDPR}. Since \(\mathcal D\)
is dense in \(\C\), the action is faithful and \(\mathcal G(\Gamma)\cong V\).

\section{Schreier graphs, separators and returns}\label{sec:graphs}

For a finitely generated subgroup of \(V\), a single point of
\(\C\) with finite stabiliser suffices to deduce virtual freeness
(Lemma~\ref{lem:tree}).
To find such a point we shall use the relation between loops in a
coset graph and returns to an open set (Lemma~\ref{lem:return}).

\subsection{From end-cones to bounded separation}
If a finitely generated subgroup \(G\le V\) has a free orbit, its
Cayley graph is an orbital graph and is therefore quasi-isometric
to a tree by \cite[Theorem~A]{HSZ}. For a free orbit in the circle
model of \(V\), Matte Bon and Triestino \cite[Proposition~2.1]{MBT}
deduce virtual freeness using bounded separation. We use the same
criterion when the stabiliser of a point of \(\C\) is finite.

An infinite graph \(\Lambda\) has \emph{bounded separation} if
there is a constant \(K\) such that every finite subgraph \(H\) of
\(\Lambda\) admits a set \(Z\subseteq V(H)\) with \(|Z|\le K\) for which
each component of \(H-Z\) has at most \(|V(H)|/2\) vertices
\cite[Definition~1.1]{HMa}. By Hume and Mackay \cite[Theorem~1.2]{HMa},
an infinite finitely generated group is virtually free if and only
if its Cayley graph has bounded separation.

Let \(G\le V\) be finitely generated and fix \(y\in\C\) with
\(G_y\) finite. We want to transfer separators
from the context-free graph \(\Gamma=\operatorname{Sch}(\mathcal D,V;A)\)
of Section~\ref{sec:prelim} to the Cayley graph of \(G\). We take
\(A\) to contain the chosen finite generating set of \(G\).
If \(y\in\mathcal D\), the map \(g\mapsto yg\) takes edges to edges
and has fibres of size \(|G_y|\), so bounded separation of \(\Gamma\)
would suffice by \cite[Lemma~1.3]{BST}.

In general \(y\) need not lie in \(\mathcal D\). For each finite
subgraph \(H\) of the Cayley graph we shall choose \(x\in\mathcal D\)
so that the fibres of \(g\mapsto xg\) on \(V(H)\) have size at most
\(|G_y|\). To separate \(H\) we shall use the following partition
of \(\Gamma\).

Following Muller and Schupp \cite{MS85}, root \(\Gamma\) at
\(o=0^\infty\) and write \(d\) for its graph distance.
For a vertex \(v\) at level \(n=d(o,v)\), the
\emph{end-cone} \(C(v)\) is the component of \(v\) after deleting
all vertices at distance less than \(n\) from \(o\). Its
\emph{frontier} is
\(\Delta(C(v))=\{u\in C(v):d(o,u)=n\}\).
Two end-cones have the same type if a label-preserving isomorphism
between them maps one frontier onto the other.

For a partition \(\mathcal P\) of the vertex set of a graph \(\Lambda\),
let \(\Lambda/\mathcal P\) be the simple graph with vertex set
\(\mathcal P\), where two distinct parts are adjacent if some edge
of \(\Lambda\) joins them. Following \cite{Rod}, we call \(\mathcal P\)
a \emph{strong tree decomposition} if \(\Lambda/\mathcal P\) is a tree.

\begin{lemma}\label{lem:frontiers}
The frontiers of the end-cones of \(\Gamma\) form a strong tree
decomposition. There is a constant \(M\) such that
\(|\Delta(C)|\le M\) for every end-cone \(C\).
\end{lemma}
\begin{proof}
Since \(L(\Gamma,o)\) is context-free, there are only finitely many
types of end-cones \cite[Theorem~4.6]{CSW}. Each frontier lies in a
finite sphere and its size depends only on the type. Hence
\(|\Delta(C)|\le M\) for some constant \(M\) independent of \(C\).
At level \(n\), two vertices belong to the same frontier precisely
when they are connected by a path avoiding all lower levels.
In particular the frontiers partition \(\mathcal D\).

An edge joins vertices whose levels differ by at most
one, and vertices joined at the same level belong to the same
frontier. Let \(\Delta(C)\) be at level \(n>0\). Each of its vertices
has a neighbour at level \(n-1\) on a shortest path to \(o\).
Any two neighbours at level \(n-1\) can be joined through \(C\)
without visiting a lower level. They therefore lie in one frontier,
the unique parent of \(\Delta(C)\). Following parents leads to
\(\{o\}\). A cycle in the quotient would give two distinct parents
to a frontier of maximal level on the cycle. Hence the quotient is a tree.
\end{proof}

We denote this tree by \(\mathcal T\), identify each vertex
\(\Delta(C)\) with \(C\) and root \(\mathcal T\) at \(C(o)=\Gamma\).
We shall separate a finite subgraph \(H\) by deleting its vertices
in just one part. We use the standard separator argument for trees
(cf.~\cite[proof of Lemma~2.3]{BST}), counting the vertices of \(H\)
that project into each branch. The tree itself may be infinite.
Only adjacency matters, so we disregard labels and directions.

\begin{figure}[!htb]
\centering
\begin{tikzpicture}[fig,x=1cm,y=.88cm,
   group/.style={draw=sea!65,thin,fill=sea!5,rounded corners=5pt},
   cut/.style={draw=clay,thick,fill=clay!8,rounded corners=5pt}]
\foreach \x/\y/\v in {0/0/o,-.85/1/a,.85/1/b,-1.58/2/c,-.12/2/d,1.18/2/e,-1.58/3/f,-.12/3/g,1.18/3/h}{
   \coordinate (\v) at (\x,-\y);
}
\draw[cut] (-1.20,-.68) rectangle (1.20,-1.32);
\draw[draw=sea,rounded corners=5pt,thick] (-1.94,-1.68) rectangle (.24,-2.32);
\foreach \i/\j in {o/a,o/b,a/c,b/d,b/e,c/d,c/f,d/g,e/h}{\draw[edge] (\i)--(\j);}
\foreach \v in {o,c,d,e,f,g,h}{
   \node[circle,fill=white,inner sep=1pt,minimum size=4.5mm] at (\v) {\(\v\)};
}
\foreach \v in {a,b}{
   \node[circle,fill=clay!8,text=clay,inner sep=1pt,minimum size=4.5mm] at (\v) {\(\v\)};
}
\node[ink] at (-.14,.86) {\(H=L\)};
\begin{scope}[xshift=6.01cm]
\foreach \x/\y/\v/\txt/\co in {0/0/r/o/ink,-.86/2/t/{c,d}/sea,1/2/u/e/ink,-1.55/3/v/f/ink,-.17/3/w/g/ink,1/3/z/h/ink}{
 \node[text=\co,inner sep=1.5pt] (\v) at (\x,-\y) {\(\{\txt\}\)};
}
\node[cut,text=clay,inner xsep=4pt,inner ysep=2.5pt] (s) at (0,-1) {\(\{a,b\}\)};
\foreach \i/\j in {r/s,s/t,s/u,t/v,t/w,u/z}{
  \draw[edge] (\i)--(\j);
}
\node[ink] at (0,.86) {\(T=L/\mathcal P\)};
\end{scope}
\node[ink] at (11.36,.86) {\(H-Z\)};
\begin{scope}[xshift=11.49cm]
\draw[group] (-.45,.34) rectangle (.45,-.34);
\draw[group] (-2.09,-1.58) rectangle (.30,-3.42);
\draw[group] (.73,-1.58) rectangle (1.77,-3.42);
\foreach \x/\y/\v/\txt in {0/0/R/o,-1.56/2/C/c,-.23/2/D/d,1.25/2/U/e,-1.56/3/V/f,-.23/3/W/g,1.25/3/Z/h}{
 \node[inner sep=2.2pt] (\v) at (\x,-\y) {\(\txt\)};
}
\foreach \i/\j in {C/D,C/V,D/W,U/Z}{\draw[edge] (\i)--(\j);}
\node[text=sea,right] at (.51,0) {\(1\)};
\node[text=sea] at (-.895,-1.24) {\(4\)};
\node[text=sea] at (1.25,-1.24) {\(2\)};
\end{scope}
\end{tikzpicture}
\caption{Of the nine vertices of \(H\), eight project into the
subtree rooted at \(\{a,b\}\). The subtrees rooted at
\(\{c,d\}\) and \(\{e\}\) account for four vertices (\(c,d,f,g\))
and two (\(e,h\)), respectively. Thus \(P=\{a,b\}\).
Deleting \(a,b\) from \(H\) leaves components of orders \(1,4,2\).}
\label{fig:tree}
\end{figure}
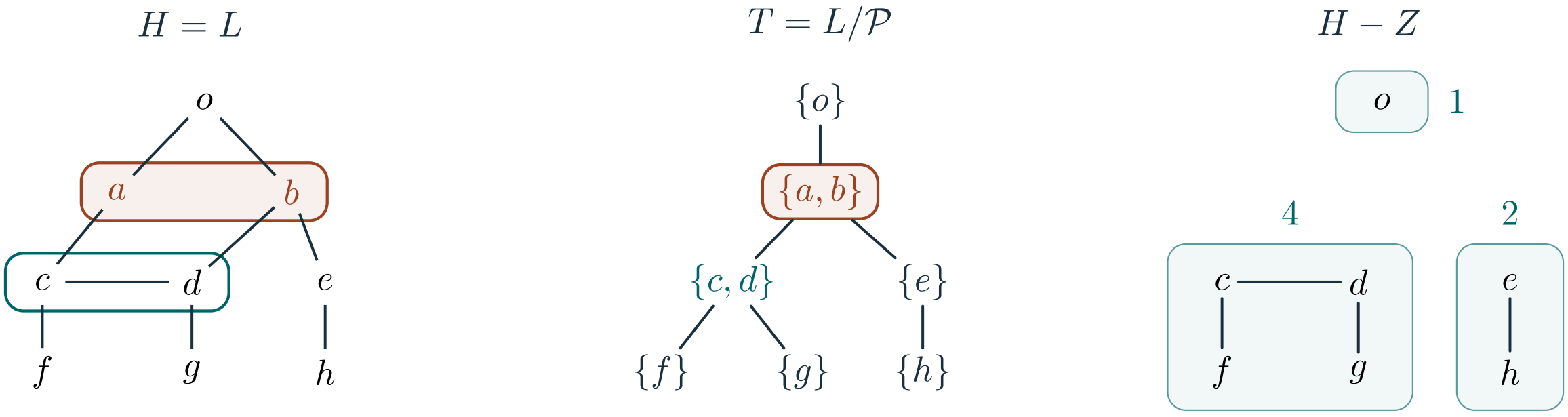

\begin{lemma}\label{lem:separator}
Let \(\mathcal P\) be a strong tree decomposition of a graph \(L\)
and let \(H\) be a non-empty finite subgraph of \(L\). There is a
part \(P\in\mathcal P\) such that, for \(Z=P\cap V(H)\), every
component of \(H-Z\) has at most \(|V(H)|/2\) vertices.
\end{lemma}
\begin{proof}
Put \(n=|V(H)|\) and \(T=L/\mathcal P\). The tree \(T\) may be
infinite. For \(v\in V(L)\) write \(\pi(v)\) for the part containing \(v\).

For \(P\in\mathcal P\) put \(Z=P\cap V(H)\). Consecutive vertices
of a path in \(H-Z\) project to equal or adjacent vertices of \(T-P\).
Thus for each component \(D\) of \(H-Z\) there is a component \(U\)
of \(T-P\) such that
\[
  V(D)\subseteq\{v\in V(H):\pi(v)\in V(U)\}.
\]
It suffices to find \(P\) such that at most \(n/2\) vertices of
\(H\) project into each component of \(T-P\).

Root \(T\) at any vertex. For each part \(Q\in\mathcal P\), let
\(T_Q\) be the subtree consisting of \(Q\) and all its descendants.
Among the parts \(P\) such that
\[
             |\{v\in V(H):\pi(v)\in V(T_P)\}|>n/2
\]
choose one of maximal depth. The root satisfies the inequality.
Every such \(P\) lies on a path from the root to some \(\pi(v)\),
\(v\in V(H)\), so there are only finitely many choices.

For each child \(Q\) of \(P\), at most \(n/2\) vertices of \(H\)
project into \(T_Q\), since otherwise \(Q\) would satisfy the same
inequality at greater depth. These subtrees are precisely the
components of \(T-P\) below \(P\). If \(P\) is not the root, the
only other component contains its parent and consists of all
vertices outside \(T_P\). Let \(k\) be the number of vertices of \(H\)
projecting into \(T_P\). By our choice of \(P\), \(k>n/2\), so exactly
\(n-k<n/2\) project into this last component (Figure~\ref{fig:tree}).
\end{proof}

In Lemma~\ref{lem:separator} only the vertices of \(P\) lying in
\(H\) are deleted. This allows us to use infinite parts, provided
we can bound their intersections with \(V(H)\).
\goodbreak
\begin{lemma}\label{lem:tree}
Let \(G\le V\) be finitely generated. If some point of \(\C\) has
finite stabiliser in \(G\), then \(G\) is virtually free.
\end{lemma}
\begin{proof}
We may assume that \(G\) is infinite. Fix \(y\in\C\) with
\(m=|G_y|<\infty\). Extend a finite symmetric
generating alphabet \(S\) of \(G\) to a finite symmetric generating
alphabet \(A\) of \(V\). Put \(\Gamma=\operatorname{Sch}(\mathcal D,V;A)\)
and let \(\mathcal T\) be the tree of its end-cones.
By Lemma~\ref{lem:frontiers}, every frontier has at most \(M\)
vertices for some fixed \(M\).
Let \(\Lambda\) be the Cayley graph of \(G\) with respect to \(S\)
and fix a non-empty finite subgraph \(H\) of \(\Lambda\).

For any \(x\in\mathcal D\) we can pull back the partition of \(\Gamma\)
by frontiers along \(g\mapsto xg\). For each end-cone \(C\) put
\[
 P_C=\{g\in G:xg\in\Delta(C)\},\qquad
 \mathcal P=\{P_C:C\in V(\mathcal T),\ P_C\ne\varnothing\}.
\]
We claim that \(\mathcal P\) is a strong tree decomposition of \(\Lambda\).
Indeed, the frontiers partition \(\mathcal D\), so the non-empty
\(P_C\) partition \(G\). If \(g\in P_C\) and \(gs\in P_D\) for
\(s\in S\) and \(C\ne D\), then \(xg\xrightarrow{s}xgs\) is an edge
of \(\Gamma\) since \(S\subseteq A\). Thus \(C,D\) are adjacent in
\(\mathcal T\). The map \(P_C\mapsto C\) identifies the quotient
\(\Lambda/\mathcal P\) with a subgraph of \(\mathcal T\). This
subgraph is connected because \(\Lambda\) is connected, so it is a tree.

We now choose \(x=x(H)\in\mathcal D\) so that
\(|P_C\cap V(H)|\le mM\) for every \(C\). Only the bound \(mM\)
needs to be independent of \(H\).
The map \(g\mapsto yg\) has fibres of size \(m\),
since \(yg=yh\) if and only if \(g\in G_yh\). Although \(y\) need
not belong to \(\mathcal D\), it suffices to find \(x\in\mathcal D\)
for which
\begin{equation}\label{eq:local}
       xg=xh\quad\Longrightarrow\quad yg=yh
                   \qquad(g,h\in V(H)).
\end{equation}
For each pair \(g,h\in V(H)\) with \(yg\ne yh\), the set
\(\C\setminus\Fix(gh^{-1})=\{z\in\C:zg\ne zh\}\) is an open
neighbourhood of \(y\). There are only finitely many such pairs,
so their neighbourhoods have an open intersection containing \(y\).
By density we may choose \(x\in\mathcal D\) in this intersection.
Then \eqref{eq:local} holds.

For \(v\in\mathcal D\), if \(xh=v\) for some \(h\in V(H)\),
then \eqref{eq:local} gives
\[
        \{g\in V(H):xg=v\}\subseteq G_yh.
\]
Thus at most \(m\) vertices of \(H\) map to \(v\). Summing over
the vertices of a frontier gives
\[
 |P_C\cap V(H)|=\sum_{v\in\Delta(C)}|\{g\in V(H):xg=v\}|
       \le m|\Delta(C)|\le mM .
\]
By Lemma~\ref{lem:separator} with \(L=\Lambda\), some \(P_C\)
gives a separator \(Z=P_C\cap V(H)\) for which each component
of \(H-Z\) has at most \(|V(H)|/2\) vertices. Since \(|Z|\le mM\)
independently of \(H\), the graph \(\Lambda\) has bounded separation.
Thus \(G\) is virtually free by \cite[Theorem~1.2]{HMa}.
\end{proof}

\subsection{Loops and returns}
We turn to the problem of finding a point with finite stabiliser.
In Section~\ref{sec:reduction} we shall consider a minimal action of
a group \(G\) on a compact space \(Y\). Given a non-empty open set
\(U\subseteq Y\), we call \(a\in G\) a \emph{return} to \(U\) if
\(Ua\cap U\ne\varnothing\), that is, if \(y,ya\in U\) for some \(y\).
The point \(y\) may depend on \(a\). We shall need infinitely many
returns to \(U\) in a prescribed subgroup \(H\le G\). We give a
sufficient condition in terms of the coset graph of \(H\).

For a finite set
\(E\subseteq G\setminus\{1\}\), draw an edge \(Hg\xrightarrow{e}Hge\)
for each \(e\in E\) and each right coset \(Hg\). Such an edge is a loop
precisely when
\[
                Hge=Hg \quad\Longleftrightarrow\quad e\in g^{-1}Hg .
\]
We say that \(E\) \emph{confines} \(H\) if each vertex carries a loop.
Equivalently, \(E\) meets every conjugate of \(H\) in \(G\).
The elements of \(E\) need not generate \(G\).

To prove Lemma~\ref{lem:return}, we shall show that finitely
many returns would give a finite cover of \(G\) in which each set
meets every right coset of a corresponding conjugate of \(H\) in
a bounded number of elements. We first rule out such a cover.
The key observation is that a loop at \(Hg\) labelled by an element
\(e\) of infinite order gives infinitely many distinct elements
\(ge^j\) in the same coset.

\begin{lemma}\label{lem:cover}
Let \(H\le G\) be confined by a finite set \(E\) of elements of
infinite order. Suppose that \(G=A_1\cup\cdots\cup A_m\) and that
\(L_1,\ldots,L_m\) are conjugates of \(H\). For every integer
\(r\ge1\) there exist \(i\in\{1,\ldots,m\}\) and \(g\in G\) such that
\(|A_i\cap L_i g|>r\).
\end{lemma}
\begin{proof}
Suppose otherwise. Among all finite covers for which there are
conjugates \(L_i\) of \(H\) with
\(r_i=\sup_{g\in G}|A_i\cap L_i g|<\infty\) for every \(i\),
choose one with the least number \(m\) of sets. We shall eliminate
\(A_1\) by enlarging the other sets.

Fix \(g\in G\). Since \(L_1\) is conjugate to \(H\), so is
\(g^{-1}L_1g\). As \(E\) confines \(H\), we may choose
\(e\in E\cap g^{-1}L_1g\). Thus \(L_1ge=L_1g\), and the elements
\[
                  ge,ge^2,\ldots,ge^{r_1+1}
\]
belong to \(L_1g\). They are distinct since \(e\) has infinite
order. At most \(r_1\) lie in \(A_1\). Hence for some
\(1\le j\le r_1+1\) we have \(ge^j\notin A_1\)
(Figure~\ref{fig:loop}). Since the sets cover \(G\), we have
\(m\ge2\) and \(ge^j\in A_i\) for some \(2\le i\le m\).

Although \(e\) and \(j\) may depend on \(g\), the set
\(P=\{e^j:e\in E,\ 1\le j\le r_1+1\}\) is finite.
Since \(ge^j\in A_i\) gives \(g\in A_i(e^j)^{-1}\), we have
\(G=\bigcup_{i=2}^{m}A_iP^{-1}\).

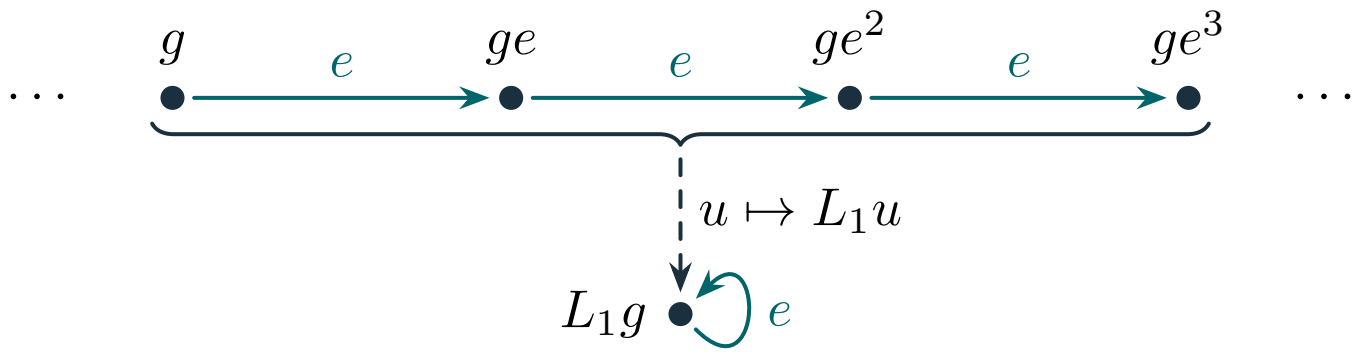
\begin{figure}[!htb]
\centering
\begin{tikzpicture}[fig,x=2.24cm,y=1cm]
  \foreach \i/\lab in {0/g,1/ge,2/ge^2,3/ge^3}{
      \node[pt,label=above:\(\lab\)] (u\i) at (\i,0) {};
  }
  \foreach \i/\j in {0/1,1/2,2/3}{
      \draw[edge,arr,sea] (u\i)--node[above]{\(e\)}(u\j);
  }
  \node at (-.4,0){\(\cdots\)};
  \node at (3.4,0){\(\cdots\)};
  \draw[edge,decorate,decoration={brace,mirror,amplitude=4pt}]
      (-.06,-.17)--(3.06,-.17);
  \node[pt,label=left:\(L_1g\)] (v) at (1.5,-1.43) {};
  \draw[edge,arr,dashed] (1.5,-.35)--node[right,inner sep=3pt,pos=.4]{\(u\mapsto L_1u\)} (v);
  \draw[edge,arr,sea] (v) to[out=-45,in=45,looseness=5,
            min distance=7mm] node[right]{\(e\)}(v);
\end{tikzpicture}
\caption{A loop at \(L_1g\) and a walk above it. For instance, if
\(r_1=2\), at least one of \(ge,ge^2,ge^3\) lies outside \(A_1\).
All three project to the same vertex.}
\label{fig:loop}
\end{figure}

Fix \(2\le i\le m\) and a right coset \(C\) of \(L_i\).
For every \(f\in P\) we have
\((A_i f^{-1}\cap C)f=A_i\cap Cf\). Since \(Cf\) is again a right
coset of \(L_i\), we get
\[
             |A_iP^{-1}\cap C|\le\sum_{f\in P}|A_i\cap Cf|
                                \le |P|r_i .
\]
This gives a cover with fewer than \(m\) sets, a contradiction.
\end{proof}

\begin{lemma}\label{lem:return}
Suppose \(G\) acts minimally by homeomorphisms on a non-empty compact
space \(Y\). If a finite set \(E\) of elements of infinite order
confines \(H\le G\), then for every non-empty open \(U\subseteq Y\)
the set
\[
                  \{a\in H:Ua\cap U\ne\varnothing\}
\]
is infinite.
\end{lemma}

\begin{proof}
Suppose that \(r=|\{a\in H:Ua\cap U\ne\varnothing\}|<\infty\).
Since \(1\) is a return, \(r\ge1\). We construct a cover
contradicting Lemma~\ref{lem:cover}.
Fix \(x\in Y\) and put
\(R=\{g\in G:xg^{-1}\in U\}\). We claim that
\(|R\cap Hg|\le r\) for every \(g\in G\). If \(a,b\in R\cap Hg\), then \(ab^{-1}\in H\) and
\[
        xa^{-1}\in U,\qquad (xa^{-1})(ab^{-1})=xb^{-1}\in U .
\]
If \(R\cap Hg\ne\varnothing\), fixing \(a\) in this intersection
therefore gives an injection \(b\mapsto ab^{-1}\) from \(R\cap Hg\)
into the set of returns in \(H\).

We next cover \(G\) by finitely many left translates of \(R\).
By minimality each \(y\in Y\) has \(yd\in U\) for some \(d\in G\),
that is, \(y\in Ud^{-1}\). These open sets cover \(Y\), so compactness
gives a finite \(D\subseteq G\) with \(Y=\bigcup_{d\in D}Ud^{-1}\).
For each \(g\in G\) choose \(d\in D\) with \(xg^{-1}\in Ud^{-1}\).
Then \(x(d^{-1}g)^{-1}=xg^{-1}d\in U\), so \(g\in dR\).
Hence \(G=\bigcup_{d\in D}dR\). For every \(d\in D\) and \(g\in G\),
left multiplication by \(d^{-1}\) gives
\[
   |dR\cap (dHd^{-1})g|=|R\cap Hd^{-1}g|\le r .
\]
This contradicts Lemma~\ref{lem:cover} with \(A_d=dR\) and
\(L_d=dHd^{-1}\).
\end{proof}

\section{Local stabilisers of periodic points}\label{sec:poles}

Let \(G\le V\) contain neither \(\Z^2\) nor an infinite torsion
subgroup. Thus every infinite subgroup of \(G\) contains an element
of infinite order. With Corollary~\ref{cor:C} in mind, we allow
\(G\) to be infinitely generated and work in any non-empty closed
invariant set \(X\subseteq\C\) on which \(G\) acts faithfully.

To apply Lemma~\ref{lem:tree} when \(G\) is finitely generated,
we need a point with finite stabiliser. We first look for a non-empty
finite set \(P\subseteq X\) such that only finitely many elements
of \(G\) fix a neighbourhood of \(P\) pointwise. For infinite \(G\)
we shall construct \(P\) from a single element of infinite order
(Lemma~\ref{lem:poles}). In Section~\ref{sec:reduction} we reduce
the number of points to one.

\subsection{Local stabilisers}
For \(x\in\C\) the \emph{local stabiliser} of \(x\) in \(G\) is
\[
       J_x=\{g\in G:x\in\Int_{\C}\Fix(g)\}\le G_x .
\]
The interior is taken in \(\C\), even for \(x\in X\).
For a fixed \(g\in J_x\), choose a cylinder \([u]\) about \(x\)
fixed pointwise by \(g\). Then \(g\in J_z\) for all \(z\in[u]\).
In particular, if \(x_n\to x\), then \(g\in J_{x_n}\) for all
sufficiently large \(n\). We shall use this fact when passing to
a limit of tuples in Lemma~\ref{lem:fibre}. For point stabilisers
this can fail. If \(x\) is isolated in \(\Fix(g)\) and
\(x_n\in\C\setminus\{x\}\) tends to \(x\), then \(g\in G_x\) but
\(g\notin G_{x_n}\) for all sufficiently large \(n\).

We can also read \(J_x\) from \(\Gamma=\operatorname{Sch}(\mathcal D,V;A)\),
where \(\mathcal D\) is the set of eventually zero words and \(A\)
is a finite symmetric generating alphabet of \(V\). In fact,
\[
           J_x=\bigcup_{u:\,x\in[u]}\ \bigcap_{z\in[u]\cap\mathcal D}G_z .
\]
Indeed, for each prefix \(u\) of \(x\), the set \([u]\cap\mathcal D\)
is dense in \([u]\), and \(\Fix(g)\) is closed for every \(g\in G\). Thus if \(w\in A^*\) represents \(g\in G\), then
\(g\in J_x\) if and only if there is a prefix \(u\) of \(x\) such
that \(w\) labels a closed walk in \(\Gamma\) at every
\(z\in[u]\cap\mathcal D\).

By Lemma~\ref{lem:fixed-cylinder}, if \(g\in G_x\setminus J_x\)
then \(x\) is eventually periodic. Hence \(G_x=J_x\) at every
other point. For our first goal we only need the local stabilisers.
We shall compare them with the full stabilisers in
Section~\ref{sec:tuplestabs}.

\subsection{Poles}
Fix \(t\in G\) of infinite order. We want to find finitely many points
such that any \(h\in G\) fixing a neighbourhood of each of them
pointwise has finite order. This will suffice, since \(G\) has no infinite
torsion subgroup.

Consider the shift \(s\) of Section~\ref{sec:lamp}. If \(h\) fixes
neighbourhoods of \(0^\infty\) and \(1^\infty\) pointwise, all
points moved by \(h\) lie in a compact subset of
\(\C\setminus\{0^\infty,1^\infty\}\). The disjoint cylinders
\([01]s^i\), \(i\in\Z\), cover this complement. By compactness,
the moved points lie in \(Q=\bigcup_{i=a}^b[01]s^i\) for some
integers \(a\le b\). For \(k>b-a\), the sets \(Qs^{kj}\),
\(j\in\Z\), are pairwise disjoint, since their index intervals
\([a+kj,b+kj]\) are disjoint.

For a general \(t\), the role of the two endpoints is played by
the \emph{poles} of \(t\) in \(X\). Put
\[
  \Per(t)=\{x\in\C:xt^n=x\text{ for some }n\ge1\},\qquad
  P_X(t)=X\cap\bigl(\Per(t)\setminus\Int_{\C}\Per(t)\bigr).
\]
Here periodicity refers to the action of \(t\). We call \(s=t^m\),
\(m\ge1\), a \emph{normalised power} of \(t\) if \(\Fix(s)=\Per(t)\).
Thus the poles of \(t\) in \(X\) are the points of \(X\) fixed
by \(s\) at which \(s\) fixes no neighbourhood pointwise.

\begin{lemma}\label{lem:limits}
Let \(t\in G\) have infinite order. Then \(P_X(t)\) is finite
and non-empty, and \(t\) has a normalised power. For every such
power \(s\) the following hold.
\begin{enumerate}
\item[\textup{(i)}] If \(Q\subseteq X\setminus\Fix(s)\) is compact
and \(O\) is an open neighbourhood of \(P_X(t)\) in \(X\), then
\begin{equation}\label{eq:contract}
                  Qs^n\subseteq O\qquad(n\text{ sufficiently large}).
\end{equation}
In particular, there is \(k\ge1\) such that the sets \(Qs^{ki}\),
\(i\in\Z\), are pairwise disjoint.
\item[\textup{(ii)}] If \(x\in X\setminus\Int_{\C}\Fix(s)\), some
subsequence of \((xs^n)_{n\ge1}\) converges to a pole in \(P_X(t)\).
\end{enumerate}
\end{lemma}
\begin{proof}
We first choose a power fixing all the periodic points of \(t\).
By Hurtado and Militon \cite[Lemma~5.5]{HM}, two \(t\)-invariant
clopen sets \(N,D\) cover \(\C\), with \(t|_N\) of finite order
and \(F=D\cap\Per(t)\) finite. Since \(N\subseteq\Per(t)\), the
intersection \(N\cap D\) is open and finite, hence empty. For the
same reason \(D\) contains no interior point of \(\Per(t)\). Thus
\[
   \Per(t)=N\sqcup F,\qquad
   N=\Int_{\C}\Per(t),\qquad P_X(t)=X\cap F .
\]
Choose \(m\ge1\) divisible by the order of \(t|_N\) and the
periods of all points of \(F\). Then \(t^m\) fixes \(N\cup F\)
pointwise, so \(\Fix(t^m)=\Per(t)\).

Now fix any normalised power \(s=t^m\). To prove \textup{(i)},
let \(Q,O\) be as in the statement. The two compact sets
\(Q\) and \(X\setminus O\) both miss \(F\).
Indeed, \(Q\) contains no fixed point of \(s\) and
\(X\cap F\subseteq O\). Choose an open neighbourhood \(U\) of
\(F\) in \(\C\) disjoint from both sets. Thus
\[
         Q\subseteq D\setminus U,\qquad U\cap X\subseteq O .
\]
Part~\textup{(3)} of the cited lemma gives
\[
           (D\setminus U)t^r\subseteq U
                    \qquad(r\text{ sufficiently large}).
\]
Indeed, \(F\) contains both the repelling and the attracting
periodic points. Choose \(\varepsilon>0\) so that their
\(\varepsilon\)-neighbourhoods lie in \(U\). Large positive powers
of \(t\) send the complement in \(D\) of the former neighbourhood
into the latter. Taking \(r=mn\) gives
\(Qs^n\subseteq U\cap X\subseteq O\).

For disjointness take \(O=X\setminus Q\) in \eqref{eq:contract}.
Choose \(k\ge1\) such that \(Q\cap Qs^n=\varnothing\) for every
\(n\ge k\). If \(i<j\), then
\[
        (Qs^{ki}\cap Qs^{kj})s^{-ki}
             =Q\cap Qs^{k(j-i)}=\varnothing .
\]

For \textup{(ii)}, if \(xs=x\) and \(x\notin\Int_{\C}\Fix(s)\),
then \(x\) itself is a pole. Otherwise \(xs\ne x\). By compactness,
some subsequence of \(xs^n\) converges to a point \(p\in X\).
If \(p\notin P_X(t)\), choose a cylinder \(C\) about \(p\) disjoint
from the finite set \(P_X(t)\). By \eqref{eq:contract} with
\(Q=\{x\}\) and \(O=X\setminus C\), all sufficiently late terms
lie outside \(C\), a contradiction.
Finally \(s\ne1\) moves some point of \(X\) by faithfulness.
Applying \textup{(ii)} to this point shows that \(P_X(t)\ne\varnothing\).
\end{proof}

\subsection{Products of conjugates}
For \(f\in G\) write \(\Mov_X(f)=\{x\in X:xf\ne x\}\).
Fix a normalised power \(s\) of \(t\) and put
\(N=X\cap\Int_{\C}\Fix(s)\). Let \(h\in G\) fix a cylinder
about each pole in \(P_X(t)\) pointwise. Our aim is to prove
\(\Mov_X(h)\subseteq N\). Then \(h\) and \(s\) move disjoint
sets of points in \(X\). If \(h\) had infinite order, they would
therefore generate a copy of \(\Z^2\).

More generally, let \((f_i)_{i\in I}\) be a family in \(G\).
If the sets \(\Mov_X(f_i)\) are pairwise disjoint, then
\begin{equation}\label{eq:direct}
             \langle f_i:i\in I\rangle
             \cong\bigoplus_{i\in I}\langle f_i\rangle .
\end{equation}
Indeed, each \(f_i\) preserves the set of points it moves and fixes
all the others. The restrictions to \(X\) therefore commute, and
so do the \(f_i\) by faithfulness. Let \(F\subseteq I\) be finite
and \(n_i\in\Z\) for \(i\in F\). For each \(j\in F\), the product
\(\prod_{i\in F}f_i^{n_i}\) acts on \(\Mov_X(f_j)\) as \(f_j^{n_j}\).
If the product is trivial, each \(f_j^{n_j}\) fixes \(X\) pointwise
and hence is trivial.

In particular, two such elements of infinite order would generate
\(\Z^2\), and infinitely many non-trivial ones of finite order would
generate an infinite torsion subgroup. Both possibilities are
excluded by our hypotheses.

Suppose \(\Mov_X(h)\subseteq N\cup Q\), where \(Q\) is a compact
subset of \(X\setminus\Fix(s)\). By Lemma~\ref{lem:limits}\textup{(i)}
we can choose \(u=s^k\) so that the translates \(Qu^i\), \(i\in\Z\),
are pairwise disjoint. The conjugates \(u^{-i}hu^i\) may still move
points in \(N\). The next lemma shows that \(h\) fixes \(Q\) pointwise.

\begin{lemma}\label{lem:translates}
Let \(N,Q\subseteq X\) be disjoint and let \(u,h\in G\).
Suppose that \(u\) fixes \(N\) pointwise, that the sets
\(Q_i=Qu^i\), \(i\in\Z\), are pairwise disjoint, and that
\(\Mov_X(h)\subseteq N\cup Q\). Then \(h\) fixes \(Q\) pointwise.
\end{lemma}
\begin{proof}
We work throughout this proof with the action on \(X\).
For \(i\in\Z\) put \(h_i=u^{-i}hu^i\). Since \(u\) fixes \(N\) pointwise,
\[
     Q_i\cap N=\varnothing,\qquad
     \Mov_X(h_i)=\Mov_X(h)u^i\subseteq N\cup Q_i .
\]
We want the products \(h_{2i}h_{2i+1}^{-1}\) to move points only
in \(Q_{2i}\cup Q_{2i+1}\). For this it suffices that all the
\(h_i\) act in the same way on \(N\), which holds if \(Nh=N\).

We first prove \(Nh=N\). Since \((N\cup Q)h=N\cup Q\), it suffices
to show \(Qh\cap N=Qh^{-1}\cap N=\varnothing\).

Suppose that \(R=Qh\cap N\ne\varnothing\).
We construct elements of order three with pairwise disjoint
sets of moved points.
For \(x\in R\) and \(i\in\Z\) put \(x_i=xh^{-1}u^i\in Q_i\). Then
\[
       x_i h_i=xh^{-1}u^i u^{-i}hu^i=xu^i=x,\qquad
       x_i h_j=x_i\quad(j\ne i),
\]
since \(x\in N\) and \(Q_i\cap(N\cup Q_j)=\varnothing\) for
\(j\ne i\).

We shall construct two permutations whose sets of moved points
intersect precisely in \(R\). For distinct positive integers \(j,l\)
put
\[
              a=h_j^{-1}h_{-1},\qquad b=h_l^{-1}h_{-2}.
\]
The four indices are distinct. In \(X\setminus N\) the two products
can move points only in the disjoint sets \(Q_j\cup Q_{-1}\)
and \(Q_l\cup Q_{-2}\), respectively. On \(N\) the two factors
of each product cancel unless \(h^{-1}\) takes the point into
\(Q\). The exceptional set is \(N\cap Qh=R\).
For \(y\in N\setminus R\) we have \(yh^{-1}\in N\cup Q\) and
\(yh^{-1}\notin Q\), since \(y\notin Qh\). Both \(y\) and
\(yh^{-1}\) are therefore fixed by \(u\). Hence
\(ya=(yh^{-1})h_{-1}=y\) and \(yb=(yh^{-1})h_{-2}=y\).
For \(x\in R\) we have \(xh_j^{-1}=x_j\), which \(h_{-1}\) fixes.
Using the other indices in the same way gives
\[
               xa=x_j,\quad xa^{-1}=x_{-1},\quad
               xb=x_l,\quad xb^{-1}=x_{-2}.
\]
Since \(x_j,x_l\notin N\), both \(a\) and \(b\) move every
\(x\in R\). We have therefore proved that
\(\Mov_X(a)\cap\Mov_X(b)=R\).

Put \(c_{j,l}=b^{-1}a^{-1}ba\). As in the proof of
\cite[Lemma~4.5]{BSD}, we trace the cycles of this commutator. For \(x\in R\) the
successive images of \(x,x_j,x_l\) under the four factors, read
from left to right, are
\[
\begin{array}{c|cccc}
       & b^{-1}&a^{-1}& b &a\\ \hline
 x     &x_{-2}&x_{-2}&x&x_j\\
 x_j   &x_j&x&x_l&x_l\\
 x_l   &x&x_{-1}&x_{-1}&x
\end{array}
\]
Thus \(c_{j,l}\) cycles \(x,x_j,x_l\) for every \(x\in R\).
We claim that it fixes every \(z\in X\setminus(R\sqcup Ra\sqcup Rb)\).
At most one of \(a,b\) moves \(z\), since \(z\notin R\).
If only \(a\) moves \(z\), then \(za^{-1}\notin R\) since
\(z\notin Ra\). As \(za^{-1}\in\Mov_X(a)\), it is fixed by \(b\),
so \(zc_{j,l}=za^{-1}a=z\). If only \(b\) moves \(z\), then
\(zb^{-1}\notin R\) since \(z\notin Rb\), and similarly
\(zc_{j,l}=zb^{-1}b=z\). Points fixed by both are fixed by the product.

To cancel the action on \(R\), take distinct positive integers
\(i,j,l\). For each \(x\in R\) the cycles of \(c_{j,l}\) and
\(c_{i,j}\) through \(x\) give
\[
            (x\,x_j\,x_l)(x\,x_i\,x_j)=(x_i\,x_j\,x_l).
\]
For each index \(i\) the map \(x\mapsto x_i\) is injective on \(R\),
and the \(Q_i\) are disjoint. Thus \(c_{j,l}c_{i,j}\) induces the
cycle \((x_i\,x_j\,x_l)\) for every \(x\in R\) and fixes every other
point of \(X\) (Figure~\ref{fig:triple}).

\begin{figure}[htbp]
\centering
\begin{tikzpicture}[fig,x=1cm,y=1cm]
\foreach \p/\u in {a/0,b/4.7,c/9.7}{
  \node[pt,label=above:\(x\)] (\p x) at (\u,1.66) {};
  \node[pt,label=left:\(x_i\)] (\p i) at (\u-1.22,.84) {};
  \node[pt,label=below:\(x_j\)] (\p j) at (\u,0) {};
  \node[pt,label=right:\(x_l\)] (\p l) at (\u+1.22,.84) {};
}
\foreach \A/\B in {x/j,j/l,l/x}{\draw[edge,arr,sea] (a\A)--(a\B);}
\foreach \A/\B in {x/i,i/j,j/x}{\draw[edge,arr,clay] (b\A)--(b\B);}
\foreach \A/\B in {i/j,j/l,l/i}{\draw[edge,arr] (c\A)--(c\B);}
\node[sea] at (0,-.87) {\(c_{j,l}\)};
\node[clay] at (4.7,-.87) {\(c_{i,j}\)};
\node[ink] at (9.7,-.87) {\(c_{j,l}c_{i,j}\)};
\node at (2.35,-.87) {\(\cdot\)};
\node at (7.2,-.87) {\(=\)};
\end{tikzpicture}
\caption{The two cycles and their product, for one \(x\in R\).
The first sends \(x\) to \(x_j\) and the second sends \(x_j\) back
to \(x\). The product fixes \(X\setminus(Q_i\cup Q_j\cup Q_l)\) pointwise.}
\label{fig:triple}
\end{figure}
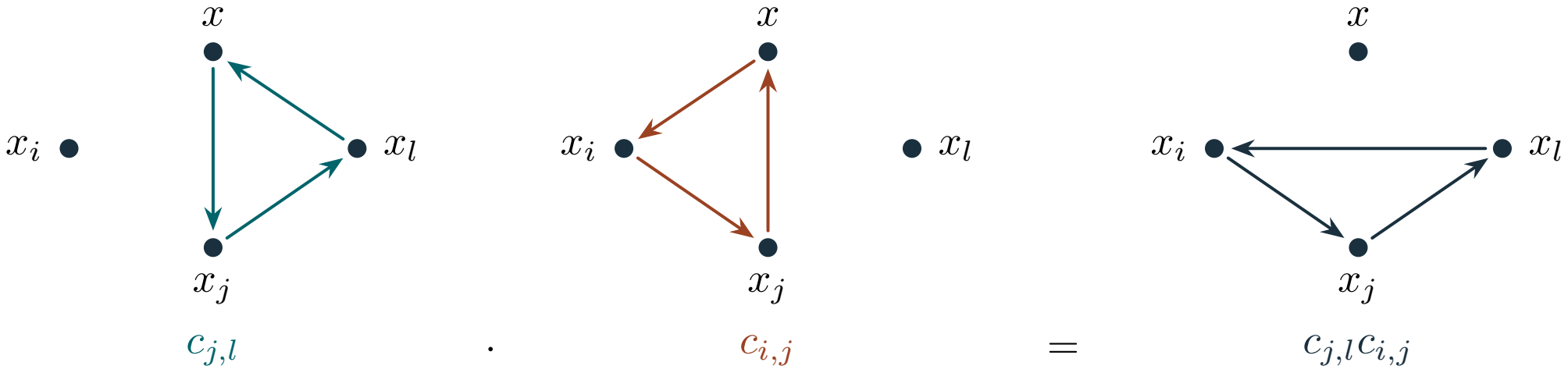

Since \(R\ne\varnothing\), the action of \(c_{j,l}c_{i,j}\) on \(X\)
has order three. By faithfulness the product has order three in \(G\).
Taking \((i,j,l)=(3n+1,3n+2,3n+3)\) for \(n\ge0\) gives products
with pairwise disjoint sets of moved points. By \eqref{eq:direct}
they generate a copy of
\(\bigoplus_{n\ge0}C_3\), an infinite torsion subgroup of \(G\).
Thus \(Qh\cap N=\varnothing\).

Applying the same argument to \(h^{-1}\) gives
\(Qh^{-1}\cap N=\varnothing\). Thus \(Qh\subseteq Q\) and
\(Qh^{-1}\subseteq Q\), whence \(Qh=Q\) and \(Nh=N\).

For \(x\in N\) we now have \(xh\in N\), so
\(xh_i=xhu^i=xh\) for all \(i\).
Suppose \(h\) moves a point
of \(Q\) and put \(d_i=h_{2i}h_{2i+1}^{-1}\) for \(i\ge1\).
On \(Q_{2i}\) the first factor acts non-trivially and preserves
\(Q_{2i}\), while the second fixes it pointwise. On \(N\) the two
factors cancel. Thus
\[
       \varnothing\ne\Mov_X(d_i)\subseteq Q_{2i}\cup Q_{2i+1}.
\]
These sets are pairwise disjoint, and the \(d_i\) have the same
order since \(d_{i+1}=u^{-2}d_i u^2\). By \eqref{eq:direct}
they generate an infinite torsion subgroup if the order is finite,
whereas \(\langle d_1,d_2\rangle\cong\Z^2\) otherwise. Both are
impossible. Hence \(h\) fixes \(Q\) pointwise.
\end{proof}

We now use the disjoint translates from Lemma~\ref{lem:limits}
to show that the local stabilisers of the poles have finite intersection.

\begin{lemma}\label{lem:poles}
For every \(t\in G\) of infinite order, the group
\(\bigcap_{p\in P_X(t)}J_p\) is finite.
\end{lemma}
\begin{proof}
Choose a normalised power \(s\) of \(t\) by Lemma~\ref{lem:limits}.
Put \(N=X\cap\Int_{\C}\Fix(s)\). Then
\[
                 X\cap\Fix(s)=N\sqcup P_X(t).
\]
Take \(h\in\bigcap_{p\in P_X(t)}J_p\) and put
\[
           Q=X\setminus\bigl(N\cup\Int_{\C}\Fix(h)\bigr).
\]
The set \(Q\) is closed in \(X\), hence compact. It misses
\(\Fix(s)\), since \(P_X(t)\subseteq\Int_{\C}\Fix(h)\).
Moreover, \(\Mov_X(h)\subseteq N\cup Q\).
By Lemma~\ref{lem:limits}\textup{(i)} there is a power \(u=s^k\)
for which the sets \(Qu^i\), \(i\in\Z\), are pairwise disjoint.
Since \(u\) fixes \(N\) pointwise, Lemma~\ref{lem:translates}
shows that \(h\) fixes \(Q\) pointwise. Thus
\[
              \Mov_X(h)\subseteq N,\qquad
              \Mov_X(s)\subseteq X\setminus N .
\]
If \(h\) had infinite order, \eqref{eq:direct} would give
\(\langle h,s\rangle\cong\Z^2\). Hence
\(\bigcap_{p\in P_X(t)}J_p\) is a torsion subgroup and is finite
by hypothesis.
\end{proof}

\subsection{From local stabilisers to point stabilisers}\label{sec:tuplestabs}
By Lemma~\ref{lem:poles} only finitely many elements of \(G\)
fix a neighbourhood of each pole of \(t\) pointwise. The pointwise
stabiliser of the poles is infinite, since it contains the infinite
cyclic group generated by a normalised power of \(t\). We now
compare these two stabilisers for an arbitrary tuple.

For \(d\ge1\) and \(\bx=(x_1,\ldots,x_d)\in\C^d\) write
\(G_{\bx}=\bigcap_i G_{x_i}\) for its stabiliser and
\(J_{\bx}=\bigcap_i J_{x_i}\) for its \emph{joint local stabiliser}.
For \(g\in G\) write \(\bx g=(x_1g,\ldots,x_dg)\) for the diagonal action.
Since \(g\) maps neighbourhoods of each \(x_i\) onto neighbourhoods
of \(x_i g\),
\[
        G_{\bx g}=g^{-1}G_{\bx}g,\qquad J_{\bx g}=g^{-1}J_{\bx}g .
\]

Our aim is to prove that \(G_{\bx}\) is virtually cyclic whenever
\(J_{\bx}\) is finite. We first consider a single point \(x\).
Two elements \(g,h\in G_x\) have the same \emph{germ} at \(x\)
if they agree on some cylinder about \(x\), equivalently if
\(gh^{-1}\in J_x\). Thus the group of germs at \(x\) is \(G_x/J_x\).

Bleak and Lanoue \cite[Theorem~1]{BL} computed the groups of germs
of \(nV\). For \(V\) the group of germs is infinite cyclic at an
eventually periodic word and trivial elsewhere. We recall the
calculation for \(G\le V\) in terms of prefix lengths, since we
shall use the resulting homomorphism in each coordinate of \(\bx\).

\begin{lemma}\label{lem:length}
Fix \(x\in\C\). For \(g\in G_x\) let \(u\mapsto v\) be a prefix
rule of \(g\) at \(x\). The change in prefix length gives a
homomorphism independent of the choice of rule,
\begin{equation}\label{eq:germ}
        \ell_x:G_x\longrightarrow\Z,\qquad
        \ell_x(g)=|v|-|u|,\qquad \ker\ell_x=J_x .
\end{equation}
\end{lemma}
\begin{proof}
We first check that the integer \(\delta=|v|-|u|\) depends only on
\(g\) and \(x\). For \(n\ge |u|\), write the prefix of \(x\)
of length \(n\) as \(x|_n=u\alpha\). Since \(xg=x\), the word
\(v\alpha\) is the prefix of \(x\) of length \(n+\delta\). Thus
\[
  \bigl((x|_n)\eta\bigr)g=(v\alpha)\eta=(x|_{n+\delta})\eta
  \qquad(\eta\in\C).
\]
In particular, \([x|_n]g=[x|_{n+\delta}]\). If another description
of the same \(g\) uses the rule \(u'\mapsto v'\) at \(x\), put
\(\delta'=|v'|-|u'|\). For \(n\ge\max\{|u|,|u'|\}\) we obtain
\[
             [x|_{n+\delta}]=[x|_n]g=[x|_{n+\delta'}].
\]
Since \([x|_{k+1}]\subsetneq[x|_k]\) for every \(k\ge0\), we have
\(\delta=\delta'\). Hence \(\ell_x\) is well defined.

We next prove additivity. Let \(g_1,g_2\in G_x\) have rules
\(u_1\mapsto v_1\) and \(u_2\mapsto v_2\) at \(x\), respectively,
and put \(\delta_i=\ell_x(g_i)\). For all sufficiently large \(n\) we
have \(n\ge |u_1|\) and \(n+\delta_1\ge |u_2|\). Applying the formula
for the image of a word first to
\(g_1\) and then to \(g_2\) gives, for every \(\eta\in\C\),
\[
   (x|_n)\eta \xrightarrow{g_1} (x|_{n+\delta_1})\eta
              \xrightarrow{g_2} (x|_{n+\delta_1+\delta_2})\eta .
\]
Hence \(g_1g_2\) replaces the prefix of length \(n\) of \(x\)
by the prefix of length \(n+\delta_1+\delta_2\). It follows that
\[
   \ell_x(g_1g_2)=(n+\delta_1+\delta_2)-n
                 =\ell_x(g_1)+\ell_x(g_2).
\]

It remains to determine the kernel. Let \(g\in G_x\) have rule
\(u\mapsto v\) at \(x\) and put \(\delta=\ell_x(g)\).
If \(\delta=0\), then \(u\) and \(v\) are prefixes of \(x\) of the same
length. Thus \(u=v\) and \(g\) fixes \([u]\) pointwise.
Conversely, if \(g\in J_x\), then \(g\) fixes \([x|_n]\) pointwise
for all sufficiently large \(n\). Hence
\([x|_{n+\delta}]=[x|_n]g=[x|_n]\), so \(\delta=0\).
\end{proof}

Thus \(G_x/J_x\) embeds in \(\Z\). For a tuple \(\bx\) we combine
the homomorphisms in \eqref{eq:germ} to obtain a homomorphism
\(G_{\bx}\to\Z^d\) with kernel \(J_{\bx}\).
If this kernel is finite, two linearly independent vectors in the
image would give a copy of \(\Z^2\) in \(G_{\bx}\).

\begin{lemma}\label{lem:vc}
If \(J_{\bx}\) is finite, then \(G_{\bx}\) is virtually cyclic.
In particular, for \(t\in G\) of infinite order the setwise stabiliser
of \(P_X(t)\) is virtually cyclic.
\end{lemma}
\begin{proof}
By Lemma~\ref{lem:length} the homomorphism
\[
  \ell:G_{\bx}\longrightarrow\Z^d,\qquad
  g\longmapsto(\ell_{x_1}(g),\ldots,\ell_{x_d}(g))
\]
has kernel \(\bigcap_{i=1}^d\ker(\ell_{x_i}|_{G_{\bx}})=J_{\bx}\).
Thus each fibre over an element of the image is a coset of the
finite group \(J_{\bx}\).
We claim that \(\ell(G_{\bx})\) has rank at most one. Otherwise
choose \(a,b\in G_{\bx}\) with linearly independent images.
Since \(\ell(a^i b a^{-i})=\ell(b)\) for every \(i\ge0\), all these
conjugates of \(b\) lie in the finite coset \(J_{\bx}b\). Thus
\[
             a^i b a^{-i}=a^j b a^{-j}
             \qquad\text{for some }0\le i<j.
\]
It follows that \(a^{j-i}\) commutes with \(b\). Any relation
\(a^{(j-i)m}b^n=1\) gives \((j-i)m\ell(a)+n\ell(b)=0\), whence
\(m=n=0\). Thus \(\langle a^{j-i},b\rangle\cong\Z^2\), a contradiction.

As a subgroup of \(\Z^d\) of rank at most one,
\(\ell(G_{\bx})\) is cyclic. If the image is trivial, then
\(G_{\bx}=J_{\bx}\) is finite. Otherwise choose \(a\in G_{\bx}\)
such that \(\ell(a)\) generates the image. For each \(g\in G_{\bx}\)
there is \(n\in\Z\) with \(\ell(g)=n\ell(a)\). Thus
\(ga^{-n}\in\ker\ell=J_{\bx}\), so
\[
       G_{\bx}=\bigcup_{j\in J_{\bx}} j\langle a\rangle,
       \qquad [G_{\bx}:\langle a\rangle]\le |J_{\bx}|.
\]

To prove the second assertion, apply the first to a tuple listing
\(P_X(t)\), using Lemma~\ref{lem:poles}.
Its pointwise stabiliser has finite index in the setwise stabiliser
because the latter permutes the finite set of poles.
\end{proof}

To use this result in the coset graph of a virtually cyclic
subgroup, we need to know how the set of poles changes when we
take powers or conjugates. If \(t\in G\) has infinite order, then
\(\Per(t^m)=\Per(t)\) for \(m\ne0\). For \(g\in G\) we have
\(xg\in\Per(g^{-1}tg)\) if and only if \(x\in\Per(t)\).
Since \(g\) is a homeomorphism preserving \(X\), we obtain
\begin{equation}\label{eq:poles}
           P_X(t^m)=P_X(t),\qquad P_X(g^{-1}tg)=P_X(t)g
           \qquad(m\ne0,\ g\in G).
\end{equation}

To compare the poles of two elements in a virtually cyclic subgroup,
we use the standard index bound
\begin{equation}\label{eq:index}
                    [H:H\cap K]\le [L:K]\qquad(H,K\le L),
\end{equation}
given by the injection \((H\cap K)h\mapsto Kh\), \(h\in H\).
In particular, every subgroup of a virtually cyclic group is virtually
cyclic.

\begin{lemma}\label{lem:common}
Let \(K\le G\) be virtually cyclic and let \(a\in K\) have infinite
order. Then \([K:\langle a\rangle]<\infty\) and
\(P_X(b)=P_X(a)\) for every \(b\in K\) of infinite order.
\end{lemma}
\begin{proof}
Choose a cyclic subgroup \(C\) of finite index in \(K\).
By \eqref{eq:index}, \([\langle a\rangle:\langle a\rangle\cap C]\le[K:C]\).
Thus \(\langle a\rangle\cap C\) is infinite, so it has finite index
in the cyclic group \(C\) and hence in \(K\). In particular
\([K:\langle a\rangle]<\infty\).
Let \(b\in K\) have infinite order. Two distinct powers of \(b\)
belong to the same right coset of
\(\langle a\rangle\), so \(b^m=a^n\) for some non-zero integers \(m,n\).
By \eqref{eq:poles} we obtain
\(P_X(a)=P_X(a^n)=P_X(b^m)=P_X(b)\).
\end{proof}

We now return to confinement. For a virtually cyclic subgroup,
the label of a loop at a coset determines a translate of the set
of poles, provided the label has infinite order. If a finite set
of such labels gives a loop at every coset, the set of poles
has finite orbit.

\begin{lemma}\label{lem:unconf}
If \(G\) is not virtually cyclic, no virtually cyclic subgroup of \(G\)
is confined by a finite set of elements of infinite order.
\end{lemma}
\begin{proof}
Suppose that a finite set \(E\subseteq G\) of elements of infinite
order confines a virtually cyclic subgroup \(H\le G\).
We compare the labels of loops at \(H\) and \(Hg\) in the coset graph.
Fix \(t\in E\cap H\). For each \(g\in G\) choose
\(e\in E\) with \(Hge=Hg\), that is, \(e\in g^{-1}Hg\).
Thus \(g^{-1}tg\) and \(e\) have infinite order and lie in the same
virtually cyclic group
\(g^{-1}Hg\). By \eqref{eq:poles} and Lemma~\ref{lem:common},
\[
                P_X(t)g=P_X(g^{-1}tg)=P_X(e).
\]
Thus the orbit of \(P_X(t)\) has at most \(|E|\) elements.
Its setwise stabiliser has finite index in \(G\) by the
orbit--stabiliser formula and is virtually cyclic by Lemma~\ref{lem:vc}.
Hence \(G\) is virtually cyclic, a contradiction.
\end{proof}

\section{From a finite tuple to one point}\label{sec:reduction}

\begin{proposition}\label{prop:point}
Let \(G\le V\) contain neither \(\Z^2\) nor an infinite torsion subgroup.
Let \(X\subseteq\C\) be a non-empty closed invariant set on which \(G\)
acts faithfully. Some point of \(X\) has finite stabiliser.
If \(G\) is not virtually cyclic, \(X\) contains a minimal invariant
Cantor set \(Y\) such that \(J_y\) is finite for every \(y\in Y\).
\end{proposition}

\begin{proof}[Reduction to the case where \(G\) is not virtually cyclic]
For finite \(G\) the first assertion is immediate. If \(G\) is infinite
and virtually cyclic, choose \(t\in G\) with
\([G:\langle t\rangle]<\infty\). For a normalised power \(s=t^m\),
we have \([G:\langle s\rangle]=m[G:\langle t\rangle]<\infty\). Take \(x\in X\) moved by \(s\),
using faithfulness. Since \(\Per(s)=\Fix(s)\), the orbit
\(x\langle s\rangle\) is infinite. Thus \(G_x\cap\langle s\rangle=\one\), and \eqref{eq:index} gives
\(|G_x|\le[G:\langle s\rangle]\).
\end{proof}

For the rest of the proof of Proposition~\ref{prop:point}, assume
that \(G\) is not virtually cyclic. It suffices to prove the second
assertion. Indeed, a Cantor set is uncountable,
whereas only countably many words are eventually periodic. At all
other points \(G_y=J_y\) by Lemma~\ref{lem:fixed-cylinder}.

We minimise the length \(d\) of a non-empty tuple of points of
\(X\) with finite joint local stabiliser. If \(d\ge2\), deleting
the last coordinate makes this stabiliser infinite. For a suitable
choice of the tuple, we shall find a non-empty open set to which
the resulting subgroup has infinitely many returns by
Lemma~\ref{lem:return} but only finitely many by
Lemma~\ref{lem:finite-returns}.

\subsection{A minimal set of tuples}\label{sec:minimal}
Since \(G\) is infinite and has no infinite torsion subgroup, we may
choose \(t\in G\) of infinite order. By Lemmas~\ref{lem:limits}
and~\ref{lem:poles}, listing
the points of \(P_X(t)\) gives a non-empty finite tuple with finite
joint local stabiliser.
Let \(d\) be the least positive integer for which
\[
           \Omega=\{\bx\in X^d:J_{\bx}\text{ is finite}\}
\]
is non-empty. For \(1\le i\le d\), write \(\pi_i:X^d\to X\)
for the \(i\)-th coordinate projection. Fix a normalised power
\(s\) of \(t\).

To apply Lemma~\ref{lem:return} we need a compact set \(Y\) of
possible last coordinates on which \(G\) acts minimally. We choose
\(Y\) so that \(s\) moves some point of \(Y\). By
Lemma~\ref{lem:limits}\textup{(ii)} this ensures that \(Y\) contains
a pole of \(t\), as needed in Lemma~\ref{lem:compress}.

\begin{lemma}\label{lem:minimal}
The set \(\Omega\) is compact and \(G\)-invariant. It contains a
non-empty closed invariant set \(W\) on which \(G\) acts minimally
and whose last coordinate projection \(Y=\pi_d(W)\) is a Cantor
set. The action on \(Y\) is minimal and \(s\) moves some point of \(Y\).
\end{lemma}
\begin{proof}
Invariance follows from \(J_{\bx g}=g^{-1}J_{\bx}g\).
To prove compactness we show that \(\Omega\) is closed in \(X^d\).
Indeed,
\begin{equation}\label{eq:omega}
   X^d\setminus\Omega
      =\bigcup_{\substack{e\in G\\ e\text{ of infinite order}}}
            (X\cap\Int_{\C}\Fix(e))^d .
\end{equation}
For the first inclusion, an infinite \(J_{\bx}\) contains an
element \(e\) of infinite order. Conversely, if \(e\in J_{\bx}\)
has infinite order, then \(J_{\bx}\) contains the infinite subgroup
\(\langle e\rangle\).
Thus the complement of \(\Omega\) is open and \(\Omega\) is compact.

Choose \(W\subseteq\Omega\) minimal among the non-empty closed
\(G\)-invariant subsets. Such a set exists by Zorn's lemma, since
every nested family of these sets has non-empty intersection by
compactness. For each \(\bx=(x_1,\ldots,x_d)\in W\), the orbit
closure \(\overline{\bx G}\) is a non-empty closed invariant
subset of \(W\), hence equals \(W\). By continuity of the projection
\(\pi_i\), the orbit \(x_iG\) is dense in \(\pi_i(W)\).
Thus each projection is a compact minimal \(G\)-space.

We now show that \(s\) moves a point of at least one projection.
If \(s\) fixed \(W\) pointwise, then for any \(\bx\in W\) we would
have \(s\in G_{\bx g}=g^{-1}G_{\bx}g\) for all \(g\in G\), since
\(\bx g\in W\). Thus \(\{s\}\) would confine \(G_{\bx}\).
But \(\bx\in\Omega\) makes \(G_{\bx}\) virtually cyclic by
Lemma~\ref{lem:vc}, contradicting Lemma~\ref{lem:unconf}.

Some tuple in \(W\) therefore has a coordinate moved by \(s\).
Permuting the coordinates of \(W\) preserves membership in \(\Omega\)
and commutes with the action of \(G\). We may therefore take the
moved coordinate to be the last one. Its \(s\)-orbit is infinite
since \(\Per(s)=\Fix(s)\), so
\(Y=\pi_d(W)\) is infinite. If \(Y\) had an isolated point, every
orbit would meet its open singleton by minimality. Then \(Y\) would
be a single orbit of isolated points, contradicting compactness.
Hence \(Y\) is a Cantor set,
being a non-empty closed subset of \(\C\) without isolated points.
\end{proof}

Fix \(W\) and \(Y\) as in Lemma~\ref{lem:minimal}. If \(d=1\),
then \(Y=W\) and \(J_y\) is finite for every \(y\in Y\), as desired.
When \(d\ge2\), we vary the last coordinate of a tuple in \(W\)
over \(Y\). The resulting tuple need only lie in \(\Omega\),
since this is precisely the condition that its joint local
stabiliser be finite.

\goodbreak
\subsection{Moving a closed set in the last coordinate}
Suppose \(d\ge2\). We now fix only the first \(d-1\) coordinates.
For \(\bx=(x_1,\ldots,x_{d-1})\in X^{d-1}\) put
\[
 H_{\bx}=J_{\bx}=\bigcap_{i=1}^{d-1}J_{x_i},\qquad
 T_{\bx}=\{y\in Y:(\bx,y)\in\Omega\}
        =\{y\in Y:|H_{\bx}\cap J_y|<\infty\}.
\]
The \emph{fibre} \(T_{\bx}\) is closed in \(Y\), since it is the
inverse image of the closed set \(\Omega\) under \(y\mapsto(\bx,y)\).
Every tuple \((\bx,y)\in W\) gives a non-empty fibre.
For \(y\in Y\) and \(g\in G\), invariance of \(\Omega\) and \(Y\) gives
\[
 y\in T_{\bx g}\quad\Longleftrightarrow\quad
 (\bx,yg^{-1})\in\Omega\quad\Longleftrightarrow\quad
 y\in T_{\bx}g .
\]
Thus \(T_{\bx g}=T_{\bx}g\). In particular \(H_{\bx}\) preserves
\(T_{\bx}\), since it fixes \(\bx\).

We shall need two consequences of the minimality of \(d\).
The first gives returns to open sets by Lemma~\ref{lem:return}.
The second will force each non-empty fibre to contain such a set.

\begin{lemma}\label{lem:fibreaction}
There is a finite set \(E\) of elements of infinite order in \(G\)
which confines \(H_{\bx}\) for every \(\bx\in X^{d-1}\).
For each \(y\in T_{\bx}\) the orbit \(yH_{\bx}\) is infinite.
\end{lemma}
\begin{proof}
By minimality of \(d\), every \((d-1)\)-tuple has infinite joint
local stabiliser, which therefore contains an element of infinite
order. As in \eqref{eq:omega}, the open sets
\((X\cap\Int_{\C}\Fix(e))^{d-1}\), for \(e\in G\) of infinite
order, cover \(X^{d-1}\). By compactness choose a finite subcover
indexed by \(E\). For each \(\bx\in X^{d-1}\) and \(g\in G\),
apply this cover to \(\bx g\) to obtain
\(e\in E\cap J_{\bx g}=E\cap g^{-1}H_{\bx}g\).
Hence \(H_{\bx}ge=H_{\bx}g\), so the same set \(E\) confines
every \(H_{\bx}\).

Fix \(\bx\in X^{d-1}\). By Lemma~\ref{lem:unconf}, \(H_{\bx}\)
is not virtually cyclic. For \(y\in T_{\bx}\) we have
\((\bx,y)\in\Omega\), so \(G_{(\bx,y)}\) is virtually cyclic by
Lemma~\ref{lem:vc}. Since \(H_{\bx}\) fixes \(\bx\), the stabiliser
of \(y\) in \(H_{\bx}\) is
\[
        H_{\bx}\cap G_y=H_{\bx}\cap G_{(\bx,y)}.
\]
This subgroup is virtually cyclic by \eqref{eq:index}. If \(yH_{\bx}\)
were finite, then \([H_{\bx}:H_{\bx}\cap G_y]=|yH_{\bx}|<\infty\).
A cyclic subgroup of finite index in \(H_{\bx}\cap G_y\) would then
have finite index in \(H_{\bx}\), a contradiction.
\end{proof}

Lemma~\ref{lem:return} now gives infinitely many returns in
\(H_{\bx}\) to any non-empty open \(U\subseteq Y\). For each
return \(a\) we can choose \(y,ya\in U\), but \(y\) may depend
on \(a\). To ensure that \(J_{(\bx,y)}\) is finite for every such
choice, we need \(U\subseteq T_{\bx}\).

Suppose a non-empty fibre has empty interior. We shall move it
into arbitrarily small neighbourhoods of a fixed finite set \(B\).
Passing to a limit of tuples will give \(\bu\in X^{d-1}\) and
\(z\in T_{\bu}\) with \(zH_{\bu}\subseteq B\), contrary to
Lemma~\ref{lem:fibreaction}.
We first show how to move a finite set off a closed set with empty interior.

\begin{lemma}\label{lem:avoid}
Suppose \(G\) acts minimally by homeomorphisms on a non-empty
compact space \(Y\). If \(F\subseteq Y\) is finite and \(T\subseteq Y\)
is closed with empty interior, then \(Fg\cap T=\varnothing\)
for some \(g\in G\).
\end{lemma}
\begin{proof}
We argue by induction on \(|F|\), allowing \(T\) to vary over all
closed sets with empty interior. The case \(F=\varnothing\) is immediate.

Fix \(p\in F\). By minimality and compactness choose a finite
\(D\subseteq G\) such that \(Y=\bigcup_{a\in D}(Y\setminus T)a^{-1}\).
To keep the other points outside \(T\) for every choice of \(a\in D\),
put \(T'=\bigcup_{a\in D}Ta^{-1}\). For \(q\in Y\) we have
\[
    q\notin T'\quad\Longleftrightarrow\quad
    qa\notin T\ \text{ for all }a\in D .
\]
The set \(T'\) is closed with empty interior, since its complement
is a finite intersection of dense open sets. By induction choose
\(h\in G\) with \((F\setminus\{p\})h\cap T'=\varnothing\).
Thus \((F\setminus\{p\})ha\cap T=\varnothing\) for every \(a\in D\).
Applying the cover to \(ph\) gives \(a\in D\) with \(pha\notin T\).
Hence \(g=ha\) satisfies \(Fg\cap T=\varnothing\).
\end{proof}

We return to the action of \(G\) on \(Y\) from Lemma~\ref{lem:minimal}.
Since \(Fg\cap T=\varnothing\) is equivalent to \(F\cap Tg^{-1}=\varnothing\),
Lemma~\ref{lem:avoid} allows us to move \(T\) away from finitely many
poles before applying Lemma~\ref{lem:limits}\textup{(i)}.

\begin{lemma}\label{lem:compress}
Let \(Y\) and \(s\) be as in Lemma~\ref{lem:minimal}.
There is a finite non-empty \(B\subseteq Y\) such that, for every
closed \(T\subseteq Y\) with empty interior and every open neighbourhood
\(O\) of \(B\) in \(Y\), some \(v\in G\) satisfies \(Tv\subseteq O\).
\end{lemma}

\begin{proof}
We first choose the finite set \(B\), independently of \(T\)
and \(O\). By Lemma~\ref{lem:minimal}, \(s\) moves some \(y\in Y\).
Set
\[
      D=Y\setminus\Int_{\C}\Fix(s),\qquad P=Y\cap P_X(t).
\]
We have \(y\in D\), and \(D\) is clopen in \(Y\), since
\(\Int_{\C}\Fix(s)\) is a finite union of cylinders by
Lemma~\ref{lem:fixed-cylinder}. As \(\Fix(s)=\Per(t)\), we have
\(D\cap\Fix(s)=P\). Moreover \(P\ne\varnothing\), since a
subsequence of \(ys^n\) converges to a pole by
Lemma~\ref{lem:limits}\textup{(ii)} and \(Y\) is closed and invariant.

By minimality the translates of \(D\) cover \(Y\). By compactness
choose \(g_1,\ldots,g_m\in G\) with \(Y=\bigcup_{i=1}^m Dg_i\).
Put
\[
 D_i=Dg_i,\qquad t_i=g_i^{-1}sg_i,\qquad
 P_i=Pg_i,\qquad B=\bigcup_{i=1}^m P_i .
\]
Thus \(B\) is finite and non-empty. Each \(t_i\) fixes
\(Y\setminus D_i\) pointwise and \(D_i\cap\Fix(t_i)=P_i\).

We shall use the following consequence of \eqref{eq:contract}.
If \(K\subseteq Y\setminus\Fix(t_i)\) is compact and \(U\) is an
open neighbourhood of \(P_i\) in \(Y\), then
\[
                   Kt_i^n\subseteq U\qquad(n\text{ sufficiently large}).
\]
Indeed, \(Kg_i^{-1}\) is a compact subset of \(X\setminus\Fix(s)\)
and \(Ug_i^{-1}\) contains \(P\). Since \(Y\) is closed in \(X\),
the set \(X\setminus(Y\setminus Ug_i^{-1})\) is open in \(X\),
contains \(P_X(t)\) and meets \(Y\) in \(Ug_i^{-1}\).
By \eqref{eq:contract} and invariance of \(Y\), we have
\((Kg_i^{-1})s^n\subseteq Ug_i^{-1}\) for all large \(n\).
Multiplying on the right by \(g_i\) proves the assertion.

Fix \(T\) and \(O\) as in the statement. By Lemma~\ref{lem:avoid}
with \(F=B\), choose \(g\in G\) with \(Bg\cap T=\varnothing\).
Then \(Q=Tg^{-1}\) is a compact subset of \(Y\setminus B\). It remains to find \(w\in G\)
with \(Qw\subseteq O\).

Since the \(D_i\) are clopen
and cover \(Y\), we can partition \(Q\) into
compact sets according to the first \(D_i\) containing each point,
\[
    Q=\bigsqcup_{i=1}^{m}Q_i,\qquad
    Q_i=(Q\cap D_i)\setminus\bigcup_{j<i}D_j .
\]
Since \(Q\cap B=\varnothing\) and \(D_i\cap\Fix(t_i)=P_i\subseteq B\),
no point of \(Q_i\) is fixed by \(t_i\). On the other hand, if
\(j>i\), then \(Q_j\cap D_i=\varnothing\), so \(t_i\) fixes
\(Q_j\) pointwise. Suppose that a product \(w\) already sends
each \(Q_j\) with \(j>i\) into \(O\). For every \(k\ge1\) we have
\[
    Q_jt_i^kw=Q_jw\quad(j>i),\qquad
    Q_it_i^kw\subseteq O\ \Longleftrightarrow\
    Q_it_i^k\subseteq Ow^{-1}.
\]
Thus we can treat \(Q_m,\ldots,Q_1\) in this order, adding each
new factor on the left. To apply the convergence above we need
\(Ow^{-1}\) to contain \(P_i\). We ensure this at every step
by requiring \(Bw\subseteq O\), since \(P_i\subseteq B\).

Put \(w_{m+1}=1\). For \(i=m,m-1,\ldots,1\), choose a positive
integer \(k_i\) so that
\[
    w_i=t_i^{k_i}w_{i+1},\qquad
    \Bigl(B\cup\bigcup_{j=i}^m Q_j\Bigr)w_i\subseteq O .
\]
The initial inclusion is \(Bw_{m+1}=B\subseteq O\). Suppose
\(w_{i+1}\) has been constructed. The preceding calculation shows
that \(Q_jt_i^kw_{i+1}\subseteq O\) for every \(j>i\) and \(k\ge1\).

It remains to send \(Q_i\cup B\) into \(U=Ow_{i+1}^{-1}\) by
a power of \(t_i\). By induction \(P_i\subseteq B\subseteq U\).
The set
\[
                 K_i=Q_i\cup\bigl(B\setminus\Fix(t_i)\bigr)
\]
is compact, being the union of a compact set and a finite set.
It contains no fixed point of \(t_i\). By the preceding convergence
we can choose \(k_i>0\) with \(K_it_i^{k_i}\subseteq U\).
The remaining points of \(B\) are fixed by \(t_i\) and already lie
in \(U\).
Thus \((Q_i\cup B)w_i\subseteq O\), completing
the induction. Taking \(v=g^{-1}w_1\) gives \(Tv=Qw_1\subseteq O\).
\end{proof}

\subsection{A non-empty fibre contains a relatively open set}
We now apply Lemma~\ref{lem:compress} to the fibre \(T_{\bx}\).
For a sequence \((v_n)\) in \(G\) with \(\bx v_n\to\bu\), we shall use
the fact that each \(k\in H_{\bu}\) belongs to \(H_{\bx v_n}\)
for all sufficiently large \(n\), depending on \(k\).

\begin{lemma}\label{lem:fibre}
For every \(\bx\in X^{d-1}\), if \(T_{\bx}\ne\varnothing\), then
\(\Int_Y T_{\bx}\ne\varnothing\).
\end{lemma}

\begin{proof}
Suppose that, for some \(\bx\in X^{d-1}\), the fibre \(T_{\bx}\)
is non-empty and has empty interior. Let \(B\subseteq Y\) be the finite set given by
Lemma~\ref{lem:compress}. For \(p\in B\) write \(p|_n\) for its
prefix of length \(n\), and put
\[
                   O_n=Y\cap\bigcup_{p\in B}[p|_n]\qquad(n\ge1).
\]
These clopen sets decrease to \(B\). Indeed, for \(u\in Y\setminus B\),
choose \(m\) larger than the lengths of its common prefixes with
the finitely many words of \(B\). Then \(u\notin O_m\).

Fix \(y\in T_{\bx}\). For each \(n\ge1\) choose \(v_n\in G\)
with \(T_{\bx}v_n\subseteq O_n\) by Lemma~\ref{lem:compress}.
The tuples \((\bx,y)v_n\) lie in the compact set
\(\Omega\cap(X^{d-1}\times Y)\). Passing to a subsequence we obtain
\[
           (\bx,y)v_{n_j}\longrightarrow(\bu,z),\qquad z\in T_{\bu}.
\]
Since \(n_j\ge j\), we have \(T_{\bx}v_{n_j}\subseteq O_{n_j}\subseteq O_j\).
Relabel this subsequence as \(v_n\). For each \(m\), all \(yv_n\)
with \(n\ge m\) belong to the closed set \(O_m\). Hence
\(z\in\bigcap_m O_m=B\).

Since \(z\in T_{\bu}\), Lemma~\ref{lem:fibreaction} gives an
infinite orbit \(zH_{\bu}\). To reach a contradiction it suffices
to show that this orbit lies in the finite set \(B\).

Fix \(k\in H_{\bu}\). We shall prove that \(k\in H_{\bx v_n}\)
for all sufficiently large \(n\). Then \(k\) preserves the fibre
\(T_{\bx v_n}=T_{\bx}v_n\), so both \(yv_n\) and \((yv_n)k\)
belong to \(O_n\) (Figure~\ref{fig:fibre}).

Write \(\bu=(u_1,\ldots,u_{d-1})\). Since \(k\in H_{\bu}\), we have
\(k\in J_{u_i}\) for each \(i\). Choose a cylinder about each
\(u_i\) fixed pointwise by \(k\). Since \(\bx v_n\to\bu\), choose \(n_0(k)\)
such that for all \(n\ge n_0(k)\) the coordinates of \(\bx v_n\)
lie in the corresponding cylinders. Thus \(k\in H_{\bx v_n}\)
for all such \(n\). For each \(m\ge1\) and \(n\ge\max\{m,n_0(k)\}\),
\[
    (yv_n)k\in T_{\bx v_n}k=T_{\bx v_n}=T_{\bx}v_n
                         \subseteq O_n\subseteq O_m .
\]
By continuity \((yv_n)k\to zk\). Since \(O_m\) is closed, \(zk\in O_m\)
for every \(m\). This holds for each \(k\in H_{\bu}\), so
\(zH_{\bu}\subseteq\bigcap_m O_m=B\).

\begin{figure}[htbp]
\centering
\begin{tikzpicture}[fig,x=1cm,y=1cm]
\draw[rounded corners=5pt,draw=sea!65,fill=sea!4] (-1.9,.46) rectangle (1.9,-1.56);
\draw[rounded corners=5pt,draw=sea!65,fill=sea!4] (3.68,.46) rectangle (5.62,-1.56);
\node[sea] at (0,.81) {\(T_{\bx v_n}=T_{\bx}v_n\subseteq O_n\)};
\node[sea] at (4.65,.81) {\(B\)};
\node (u) at (0,0) {\(yv_n\)};
\node (v) at (0,-1.10) {\((yv_n)k\)};
\node (z) at (4.65,0) {\(z\)};
\node (w) at (4.65,-1.10) {\(zk\)};
\draw[edge,arr,clay] (u)--node[right]{\(k\)}(v);
\draw[edge,arr,clay] (z)--node[right]{\(k\)}(w);
\draw[edge,arr,dashed] (u)--node[above,pos=.55]{\(n\to\infty\)}(z);
\draw[edge,arr,dashed] (v)--node[above,pos=.55]{\(n\to\infty\)}(w);
\end{tikzpicture}
\caption{For each fixed \(k\in H_{\bu}\), both \(yv_n\) and \((yv_n)k\)
belong to \(T_{\bx}v_n\subseteq O_n\) for all large \(n\).
Their limits \(z\) and \(zk\) therefore belong to \(B\).}
\label{fig:fibre}
\end{figure}
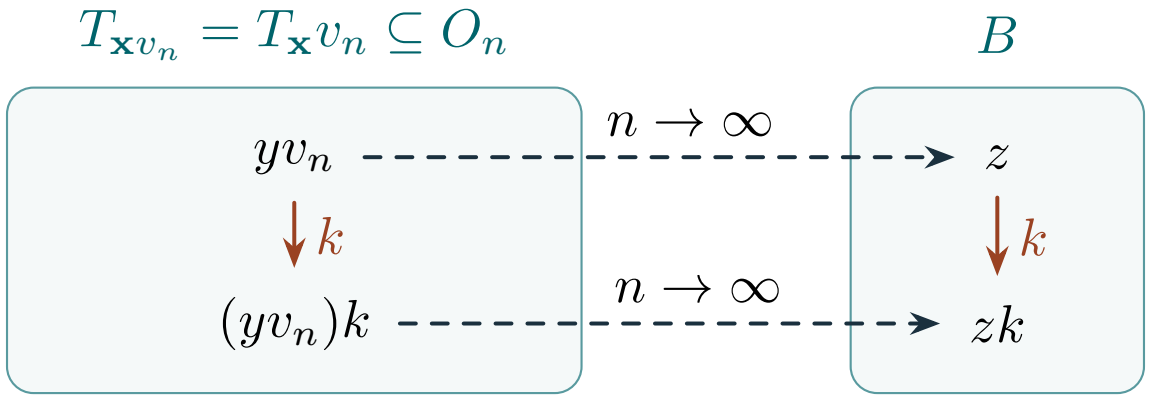

This contradicts the infinitude of \(zH_{\bu}\).
\end{proof}

\goodbreak
\subsection{Returning elements preserve the poles}
If \(a\) returns to a set fixed pointwise by \(b\), then \(b\)
and \(aba^{-1}\) fix a common point of that set. We shall place
both elements in a virtually cyclic tuple stabiliser and apply
Lemma~\ref{lem:common}.

\begin{lemma}\label{lem:finite-returns}
Let \(\bq\in X^{d-1}\) and \(U\subseteq T_{\bq}\). Suppose that a
normalised power \(b\in G_{\bq}\) of an element of infinite order
fixes \(U\) pointwise. If some coordinate of \(\bq\) belongs to
\(P_X(b)\), then
\[
           \{a\in H_{\bq}:Ua\cap U\ne\varnothing\}
\]
is finite.
\end{lemma}
\begin{proof}
Put \(H=H_{\bq}=J_{\bq}\le G_{\bq}\) and let
\(L=\{g\in G:P_X(b)g=P_X(b)\}\).
We first show that every return \(a\in H\) to \(U\) belongs to \(L\).
Choose \(y\in U\) with \(ya\in U\). Both \(b\) and \(aba^{-1}\) fix
\(\bq\), since \(a,b\in G_{\bq}\). They also fix \(y\), since
\[
             yb=y,\qquad y(aba^{-1})=(ya)ba^{-1}=(ya)a^{-1}=y .
\]
As \(y\in T_{\bq}\), we have \((\bq,y)\in\Omega\). Thus
\(G_{(\bq,y)}\) is virtually cyclic by Lemma~\ref{lem:vc}.
Applying Lemma~\ref{lem:common} in this group and using \eqref{eq:poles},
we obtain
\[
               P_X(b)a^{-1}=P_X(aba^{-1})=P_X(b).
\]
Hence \(a\in L\).

It remains to show that \(H\cap L\) is finite. By Lemma~\ref{lem:vc},
\(L\) is virtually cyclic. Since \(b\in L\) has infinite order,
\([L:\langle b\rangle]<\infty\) by Lemma~\ref{lem:common}.
Let \(p\) be a coordinate of \(\bq\) in \(P_X(b)\). Since \(b\)
is normalised, \(p\in\Fix(b)\setminus\Int_{\C}\Fix(b)\).
Thus \(b\in G_p\setminus J_p\). By Lemma~\ref{lem:length},
\(\ell_p(b)\ne0\), so \(\ell_p(b^j)=j\ell_p(b)\ne0\) for \(j\ne0\).
As \(H\le J_p\), we obtain
\[
     H\cap\langle b\rangle\le J_p\cap\langle b\rangle=\one .
\]
Applying \eqref{eq:index} to \(H\cap L\) and \(\langle b\rangle\)
inside \(L\) gives \(|H\cap L|\le[L:\langle b\rangle]<\infty\).
\end{proof}

\begin{proof}[Conclusion of the proof of Proposition~\ref{prop:point}]
Suppose \(d\ge2\). Choose \((x_1,\ldots,x_{d-1},y_0)\in W\subseteq\Omega\)
and put \(\bx=(x_1,\ldots,x_{d-1})\). Since \(y_0\in Y=\pi_d(W)\),
we have \(y_0\in T_{\bx}\). By Lemma~\ref{lem:fibre} there is a
non-empty open subset \(U\) of \(Y\) contained in \(T_{\bx}\).

Deleting the last coordinate gave us the subgroup \(H_{\bx}\).
To apply Lemma~\ref{lem:finite-returns} we need a tuple with a pole
as one of its coordinates. We shall delete \(x_1\) instead and use
the resulting local stabiliser to replace \(x_1\) by a pole while
retaining a non-empty open subset of \(U\) in the new fibre.

Fix \(z\in U\) and delete \(x_1\) from \((\bx,z)\).
By minimality of \(d\), the group
\(J_{x_2}\cap\cdots\cap J_{x_{d-1}}\cap J_z\) is infinite, with
only \(J_z\) present when \(d=2\). Since \(G\) has no infinite torsion
subgroup, choose an element \(c\) of infinite order in this intersection.
Choose \(m\ge1\) so that \(b=c^m\) is normalised. Since \(b\in J_z\),
we may replace \(U\) by \(U\cap\Int_{\C}\Fix(b)\) without losing \(z\).
If \(b\in J_{x_1}\), then \(\langle b\rangle\le J_{(\bx,z)}\),
contrary to \((\bx,z)\in\Omega\). Hence
\(x_1\notin\Int_{\C}\Fix(b)\).

By Lemma~\ref{lem:limits}\textup{(ii)} there are \(n_j\to\infty\)
and \(p\in P_X(c)=P_X(b)\) with \(x_1b^{n_j}\to p\).
Put \(\bq=(p,x_2,\ldots,x_{d-1})\). Since \(b\) fixes \(U\)
pointwise and fixes \(x_2,\ldots,x_{d-1}\), the same sequence
works for every \(y\in U\), giving
\[
  \Omega\ni(\bx,y)b^{n_j}=(x_1b^{n_j},x_2,\ldots,x_{d-1},y)
                 \longrightarrow(\bq,y).
\]
As \(\Omega\) is closed, \((\bq,y)\in\Omega\) for every \(y\in U\).
Thus \(U\subseteq T_{\bq}\).

The normalised power \(b\) fixes its pole \(p\), so \(b\in G_{\bq}\).
Lemma~\ref{lem:finite-returns} gives only finitely many returns in
\(H_{\bq}\) to \(U\). By Lemma~\ref{lem:fibreaction}, \(H_{\bq}\) is
confined by a finite set of elements of infinite order. Since \(U\)
is non-empty and open in the minimal \(G\)-space \(Y\), this
contradicts Lemma~\ref{lem:return}.

Hence \(d=1\). On the minimal Cantor set \(Y=W\) given by
Lemma~\ref{lem:minimal}, all \(J_y\)
are finite. Choosing \(y\in Y\) not eventually periodic gives
\(G_y=J_y\) by Lemma~\ref{lem:fixed-cylinder}.
\end{proof}

\begin{proof}[Proof of Theorem~\ref{thm:A}]
For \(\textup{(i)}\Rightarrow\textup{(ii)}\), let \(F\le G\) be free
of finite index. For every subgroup \(K\le G\), \eqref{eq:index} gives
\[
                        [K:K\cap F]\le [G:F].
\]
If \(K\) is a torsion group, then \(K\cap F=\one\), so \(|K|\le[G:F]\).
If \(K\) is abelian, then \(K\cap F\) is free by the Nielsen--Schreier
theorem and abelian, hence cyclic. Thus \(K\) is virtually cyclic,
which excludes \(\Z^2\).

For \(\textup{(ii)}\Rightarrow\textup{(iii)}\), apply
Proposition~\ref{prop:point} to the faithful action of \(G\) on
\(X=\C\). Finally, \(\textup{(iii)}\Rightarrow\textup{(i)}\)
is Lemma~\ref{lem:tree}.
\end{proof}

We can now express both obstructions in Theorem~\ref{thm:A}\textup{(ii)}
in terms of abelian subgroups alone.

\begin{corollary}\label{cor:abelian}
Let \(G\le V\) be finitely generated. Then \(G\) is virtually free
if and only if every abelian subgroup of \(G\) is virtually cyclic.
\end{corollary}
\begin{proof}
Necessity follows from the proof of Theorem~\ref{thm:A}.
Conversely, suppose
that every abelian subgroup of \(G\) is virtually cyclic. This
excludes \(\Z^2\). Let \(K\le G\) be a torsion subgroup. By
R\"over \cite[Theorem~3]{Rover}, \(K\) is locally finite, that is,
each of its finitely generated subgroups is finite. If \(K\) were
infinite, the theorem of Hall and Kulatilaka \cite{HK64} would give
an infinite abelian subgroup \(A\le K\). Every cyclic subgroup
of \(A\) is finite and hence has infinite index in \(A\), a
contradiction. Thus \(K\) is finite and Theorem~\ref{thm:A} applies.
\end{proof}

In Corollary~\ref{cor:abelian} it does not suffice to test finitely
generated abelian subgroups. For example, the lamplighter group of
Section~\ref{sec:lamp} contains no \(\Z^2\), so each of its finitely
generated abelian subgroups is virtually cyclic by the structure
theorem for finitely generated abelian groups. Yet it contains
\(\bigoplus_{i\in\Z}C_2\) and is not virtually free.

\section{Consequences}\label{sec:consequences}

\subsection{The word problem}
\begin{proof}[Proof of Corollary~\ref{cor:cf}]
Let \(G\) be a context-free transition group. By \cite[Theorem~A]{BDPR}
we may regard \(G\) as a finitely generated subgroup of \(V\). The Muller--Schupp theorem \cite{Dun,MS83} says
that the word problem of \(G\) is context-free if and only if \(G\)
is virtually free. The conclusion follows from Theorem~\ref{thm:A}.
\end{proof}

Keeping the hypothesis \(\Z^2\not\hookrightarrow G\) in
Corollary~\ref{cor:cf}, we may replace the absence of infinite torsion
subgroups by a uniform bound on the orders of finite subgroups.
Indeed, in the absence of both obstructions, Theorem~\ref{thm:A}
gives a free subgroup \(F\) of finite index. Its proof bounds the
order of each finite subgroup by \([G:F]\). Conversely,
\cite[Corollary~5.8]{DMPR} ensures that any \(n\) distinct elements
of an infinite torsion subgroup generate a finite subgroup of order
at least \(n\), precluding a uniform bound.

\subsection{Torsion-free and word-hyperbolic groups}
\begin{proof}[Proof of Corollary~\ref{cor:tf}]
Let \(G\le V\) be finitely generated and torsion-free. If \(G\)
contains no copy of \(\Z^2\), then \(G\) is virtually free by
Theorem~\ref{thm:A}. By Stallings \cite[5.B.3]{Stallings}, a
finitely generated torsion-free group with a free subgroup of
finite index is free.
\end{proof}

We next show that word hyperbolicity excludes both obstructions
in Theorem~\ref{thm:A}\textup{(ii)}. Recall that
a graph is \emph{hyperbolic} if, for some \(\delta\ge0\), each side of
every geodesic triangle lies within distance \(\delta\) of the union
of the other two sides. A group is \emph{word-hyperbolic} if it
has a hyperbolic Cayley graph for some finite generating set.

\begin{proof}[Proof of Corollary~\ref{cor:hyp}]
Let \(G\) be word-hyperbolic. Every torsion subgroup of \(G\) is finite
and every infinite subgroup is virtually cyclic or contains a free
group of rank two \cite[Theorem~12.2(1), (4)]{KB}. This excludes
\(\Z^2\), which is abelian and not virtually cyclic. Thus an embedding
in \(V\) implies virtual freeness by Theorem~\ref{thm:A}. The converse
follows from Bennett and Bleak \cite[Theorem~1.1]{BB}.
\end{proof}

\subsection{Surface groups}\label{sec:surface}
\begin{proof}[Proof of Corollary~\ref{cor:surface}]
The fundamental group of a closed hyperbolic surface is
word-hyperbolic and is not virtually free
\cite[Example~2.25(1)--(3), (5), (7)]{KB}.
The conclusion follows from Corollary~\ref{cor:hyp}.
\end{proof}

Let \(G=\pi_1(\Sigma)\) for a closed hyperbolic surface \(\Sigma\).
We recall why \(G\) embeds in \(2V\) \cite[\S4]{Salo}.
The Brin--Thompson group \(nV\) consists of the homeomorphisms
of \(\C^n\) given by finitely many rules on a partition into
products of cylinders, with one prefix substitution in each coordinate.
A right-angled Artin group has one generator for each vertex of a graph
and one commutation relation for each edge. Every finitely generated
right-angled Artin group embeds in \(2V\) by \cite[Theorem~1 and Lemma~1]{Salo}.

If \(\Sigma\) is orientable, \(G\) embeds in such an Artin group
by Crisp and Wiest \cite[Theorem~3(i)]{CW}, hence in \(2V\).
This argument does not cover all non-orientable surfaces. Indeed,
if \(\chi(\Sigma)=-1\), then \(G\) embeds in no right-angled Artin
group \cite[Theorem~3(ii)]{CW}.

Suppose that \(\Sigma\) is non-orientable. Its orientable double
cover is a closed hyperbolic surface, so the preceding argument
gives a subgroup \(H\le G\) of index two and an embedding
\(\rho:H\hookrightarrow 2V\). We describe the induced action of
\(G\) explicitly (cf.~\cite[proof of Corollary~1]{Salo}).
The first bit of the first word records a right coset of \(H\).
Put \(t_0=1\) and choose
\(t_1\in G\setminus H\), so \(G=Ht_0\sqcup Ht_1\).
For \(i\in\{0,1\}\) and \(z=(x,y)\in\C^2\), identify \((i,z)\)
with \((ix,y)\). Given \(g\in G\), write \(t_i g=h t_j\) with
\(h\in H\) and \(j\in\{0,1\}\). The coset \(Ht_i g\) determines \(j\),
and then \(h=t_i g t_j^{-1}\). Define
\[
                       (i,z)g=(j,z\rho(h)).
\]
For \(g'\in G\), write \(t_jg'=h't_k\) with \(h'\in H\) and
\(k\in\{0,1\}\). Then \(t_igg'=hh't_k\), giving
\(((i,z)g)g'=(k,z\rho(hh'))=(i,z)(gg')\).

For each \(g\in G\), right multiplication permutes the cosets \(Ht_i\).
Each rule \((u\xi,v\eta)\mapsto(u'\xi,v'\eta)\) of \(\rho(h)\)
gives the rule \((iu\xi,v\eta)\mapsto(ju'\xi,v'\eta)\) on
\([i]\times\C\). Together these rules define an element of
\(2V\). If \(g\) acts trivially, taking \(i=0\) gives \(g\in H\)
and \(\rho(g)=1\), so \(g=1\).

Thus in both cases the least \(n\) for which \(G\) embeds in \(nV\)
is two, by Corollary~\ref{cor:surface}.

\subsection{Free subgroups}

\begin{proof}[Proof of Theorem~\ref{thm:B} and Corollary~\ref{cor:C}]
Let \(F\le V\) be a non-abelian free group acting faithfully on
a non-empty closed invariant set \(X\subseteq\C\). Here \(J_y\)
denotes the local stabiliser of \(y\) in \(F\).
The group \(F\) is torsion-free and its abelian subgroups are
cyclic by the Nielsen--Schreier theorem. Moreover, \(F\) is not
virtually cyclic, since any subgroup of finite index contains
positive powers of two distinct basis elements, which do not commute.

By Proposition~\ref{prop:point} there is a minimal invariant Cantor
set \(Y\subseteq X\) with \(J_y\) finite for every \(y\in Y\).
Torsion-freeness gives \(J_y=\one\).

We claim that the action on \(Y\) is topologically free.
Suppose that \(f\in F\) fixes a non-empty relatively open set
\(U\subseteq Y\) pointwise. Choose \(y\in U\) and a cylinder
\([u]\) about \(y\) such that \([u]\cap Y\subseteq U\).
Since \(Y\) has no isolated points, every cylinder about \(y\)
contained in \([u]\) meets \(Y\setminus\{y\}\), hence contains
a fixed point of \(f\) distinct from \(y\).
By Lemma~\ref{lem:fixed-cylinder}, the rule of \(f\) at \(y\)
must therefore have equal input and output prefixes.
Thus \(f\in J_y=\one\).

In particular, the action on \(Y\) is faithful. If \(X\) is itself
minimal, then \(Y=X\). This proves Theorem~\ref{thm:B} and shows that
\(J_y=\one\) at every point of any faithful minimal set.

On any such \(Y\), Lemma~\ref{lem:length} gives a homomorphism
\(\ell_y:F_y\to\Z\) with kernel \(J_y=\one\). Hence \(F_y\) is
cyclic. Moreover, Lemma~\ref{lem:fixed-cylinder} gives \(F_y=J_y=\one\)
unless \(y\) is eventually periodic. There are
only countably many such words, whereas \(Y\) is uncountable.
Choose \(y\) with \(F_y=\one\). For any free basis of \(F\),
\(g\mapsto yg\) is then a label-preserving isomorphism from the
Cayley tree onto the orbital Schreier graph of \(y\).
\end{proof}

\subsection{Free normal subgroups}
Let \(N\) be a non-abelian free normal subgroup of \(G\le V\).
Corollary~\ref{cor:C} gives a point \(y\) with \(N_y=G_y\cap N=\one\).
To apply Lemma~\ref{lem:tree} we need \(G_y\) itself to be finite.
We use normality to relate \(G_y\) to the centraliser
\(C_G(N)=\{g\in G:gn=ng\text{ for all }n\in N\}\).
Here \(J_y\) denotes the local stabiliser in \(G\), so the local
stabiliser in \(N\) is \(J_y\cap N\).

\begin{proposition}\label{prop:normal}
Let \(N\) be a non-abelian free normal subgroup of \(G\le V\).
There is a minimal closed \(N\)-invariant Cantor set \(Y\) such that
\(J_y\le C_G(N)\) for every \(y\in Y\). For all but at most countably
many \(y\in Y\) we have \(G_y\le C_G(N)\). In particular, if \(G\)
is finitely generated and \(C_G(N)\) is finite, then \(G\) is
virtually free.
\end{proposition}
\begin{proof}
Apply Corollary~\ref{cor:C} to \(N\) acting on \(\C\).
For \(y\) in the resulting Cantor set \(Y\), each \(n\in J_y\cap N\)
fixes a cylinder about \(y\), hence a non-empty open subset of \(Y\)
pointwise. By Theorem~\ref{thm:B}, \(J_y\cap N=\one\).
In what follows we use minimality for \(N\) alone, since \(G\)
need not preserve \(Y\).

Fix \(y\in Y\) and \(g\in J_y\). We first show that \(g\)
commutes with every element of \(N\) taking \(y\) back into the open
neighbourhood \(U=Y\cap\Int_{\C}\Fix(g)\) of \(y\) in \(Y\).
For \(n\in N\) we have
\[
 yn\in U\quad\Longrightarrow\quad g\in J_{yn}=n^{-1}J_y n
 \quad\Longrightarrow\quad ngn^{-1}g^{-1}\in J_y\cap N=\one,
\]
since \(ngn^{-1}\) and \(g\) both belong to \(J_y\), and normality
gives \(gn^{-1}g^{-1}\in N\).

Fix \(1\ne n\in N\). We first express a positive power of \(n\)
as a product of two elements commuting with \(g\).
Since every \(N\)-orbit in \(Y\) meets \(U\),
the sets \(Ud\), \(d\in N\), cover \(Y\). By compactness choose
a finite \(D\subseteq N\) with \(Y=\bigcup_{d\in D}Ud\).
By the pigeonhole principle there are \(d\in D\) and
\(0\le i<j\le |D|\) with \(yn^i,yn^j\in Ud\).
Both \(n^id^{-1}\) and \(n^jd^{-1}\) send \(y\) into \(U\), so
\(g\) commutes with
\[
           (n^jd^{-1})(n^id^{-1})^{-1}=n^{j-i}.
\]
Put \(m=j-i\). Normality gives \(g^{-1}ng\in N\), and
\((g^{-1}ng)^m=g^{-1}n^mg=n^m\).
Both \(g^{-1}ng\) and \(n\) therefore lie in the centraliser
\(C_N(n^m)\). This group is free by the Nielsen--Schreier theorem
and its centre contains \(n^m\ne1\), so it is infinite cyclic.
The \(m\)-th power map is injective there, whence \(g^{-1}ng=n\).
Since \(n\) was arbitrary, \(g\in C_G(N)\).

For each \(y\in Y\) that is not eventually periodic,
Lemma~\ref{lem:fixed-cylinder} gives \(G_y=J_y\le C_G(N)\).
Such a point exists since \(Y\) is uncountable and there are only
countably many eventually periodic words.
If \(C_G(N)\) is finite then so is \(G_y\), and Lemma~\ref{lem:tree}
applies when \(G\) is finitely generated.
\end{proof}

\subsection{Acylindrical actions}
An action of \(G\) by automorphisms on a connected
graph with path metric \(d\) is
\emph{acylindrical} if for every \(\varepsilon>0\) there are \(R,M>0\)
such that, for all points \(x,y\) of the graph,
\[
 d(x,y)\ge R\quad\Longrightarrow\quad
 \bigl|\{g\in G:d(x,xg)\le\varepsilon,\ d(y,yg)\le\varepsilon\}\bigr|\le M .
\]

By Osin \cite[Theorems~1.1 and~1.2]{Osin}, a group \(G\) is
\emph{acylindrically hyperbolic} if and only if \(G\) is not virtually
cyclic and admits an acylindrical action on a hyperbolic graph with
an unbounded orbit. The graph need not be locally finite.

For example, the action of \(\Z\) on the line by translations is
acylindrical since \(d(x,x+n)=|n|\). Its orbits are unbounded,
but \(\Z\) is cyclic and hence is not acylindrically hyperbolic.

A word-hyperbolic group is either virtually cyclic or acylindrically
hyperbolic \cite[\S8]{Osin}. Indeed, on a Cayley graph for a finite
generating set the action \(v\cdot g=g^{-1}v\) satisfies
\(d(v,v\cdot g)=d(1,v^{-1}g^{-1}v)\). Thus the number of elements
moving any vertex by at most \(\varepsilon\) is the size of the ball
of radius \(\varepsilon\) about \(1\). For a point on an edge, taking
the nearer endpoint gives the same bound with \(\varepsilon+1\).
The vertices form a single unbounded orbit if the group is infinite.
Since virtually cyclic groups are virtually free, the next result extends the
``only if'' direction of Corollary~\ref{cor:hyp}.

\begin{corollary}\label{cor:acyl}
Every finitely generated acylindrically hyperbolic subgroup of
\(V\) is virtually free.
\end{corollary}

\begin{proof}
Let \(G\le V\) be finitely generated and acylindrically hyperbolic.
To apply Proposition~\ref{prop:normal}, we seek a non-abelian free
normal subgroup with finite centraliser.
By \cite[Theorem~1.2, (AH4)]{Osin}, \(G\) has a proper infinite
hyperbolically embedded subgroup, hence a non-trivial free normal
subgroup \(N\) by \cite[Theorem~8.1(b)]{DGO}.

Every infinite normal subgroup \(H\) of \(G\) is acylindrically
hyperbolic by \cite[Corollary~1.5]{Osin}, since
\(H\cap g^{-1}Hg=H\) for all \(g\in G\). In particular \(N\), being
free and non-trivial, is infinite and hence acylindrically hyperbolic.
Thus \(N\) is not cyclic and so is non-abelian.

Put \(C=C_G(N)\). For \(g\in G\), normality of \(N\) gives
\(g^{-1}Cg=C_G(g^{-1}Ng)=C\). The subgroups \(N\) and \(C\) commute,
and \(N\cap C\) is the centre of \(N\), which is trivial.
Hence \(NC\cong N\times C\).
The group \(NC\) is again infinite and normal in \(G\), hence
acylindrically hyperbolic. One factor must therefore be finite
\cite[Corollary~7.2(b)]{Osin}. Since \(N\) is infinite, \(C\) is
finite and Proposition~\ref{prop:normal} applies.
\end{proof}

\subsection{Ends and free products}
An infinite finitely generated group is \emph{one-ended} if removing
any finite set of vertices from a Cayley graph for a finite generating
set leaves exactly one infinite component. It has \emph{more than
one end} if some such deletion leaves at least two infinite components.
By Stallings' theorem \cite{Stallings}
(see also \cite[Theorem~9.6]{DK}), a finitely generated group has
more than one end if and only if it splits non-trivially over a
finite subgroup.

\begin{corollary}\label{cor:ends}
Every finitely generated subgroup of \(V\) is either virtually free
or one-ended. In particular, for non-trivial finitely generated
groups \(A\) and \(B\),
\[
       A*B\hookrightarrow V
       \quad\Longleftrightarrow\quad
       A\text{ and }B\text{ are virtually free}.
\]
\end{corollary}
\begin{proof}
Let \(G\le V\) be finitely generated and not one-ended. We may
assume that \(G\) is not virtually cyclic. Then \(G\) is infinite.
Since the Cayley graph is locally finite, deleting finitely many
vertices leaves only finitely many components, at least one of them
infinite. Thus \(G\) has more than one end.

By Stallings' theorem \(G\) splits non-trivially over a finite
subgroup \(C\). The two criteria of Minasyan and Osin used below
require \(|C\cap g^{-1}Cg|<\infty\) for some \(g\in G\). This holds
for every \(g\) since \(C\) is finite.

If \(G=L*_C R\), then \(C\) is proper in both factors. Hence
\(G\) is acylindrically hyperbolic by \cite[Corollary~2.2]{MO},
since we have excluded the virtually cyclic case.

Otherwise \(G\) is an HNN extension of a group \(L\) with stable
letter \(t\) and associated subgroups \(C,D\le L\), where
\(t^{-1}Ct=D\). If either subgroup equals \(L\), then
\(|C|=|D|<\infty\) gives \(C=D=L\). In this case \(t\) normalises
\(L\), so \(G=L\langle t\rangle\) and
\([G:\langle t\rangle]\le |L|<\infty\), a contradiction.
Thus \(C,D\) are both proper in \(L\), and
\cite[Corollary~2.3]{MO} gives acylindrical hyperbolicity.
In both cases \(G\) is virtually free by Corollary~\ref{cor:acyl}.

Since both factors are non-trivial, \(A*B\) splits over \(\one\)
and has more than one end. If \(A*B\) embeds in \(V\), it therefore
has a free subgroup \(F\) of finite index. Then \(A\cap F\) is
free by the Nielsen--Schreier theorem and
\([A:A\cap F]\le[A*B:F]\) by \eqref{eq:index}. The same holds for \(B\).

By Bennett and Bleak \cite[Theorem~1.1]{BB}, every finitely generated
virtually free group admits a \emph{demonstrative} embedding in \(V\),
that is, one for which distinct group elements send some fixed
non-empty cylinder to pairwise disjoint sets.
Both factors therefore admit demonstrative embeddings. This answers
\cite[\S1.6, Question~2]{BSD} for non-trivial finitely generated factors.

Conversely, if \(A\) and \(B\) are virtually free, choose such an
embedding for each factor. Then \(A*B\) embeds in \(V\) by
\cite[Theorem~1.4]{BSD}.
\end{proof}

For example, \(\Z^2*\Z\) is not word-hyperbolic, so
Corollary~\ref{cor:hyp} does not apply. Since \(\Z^2\) is not
virtually free, Corollary~\ref{cor:ends} gives
\(\Z^2*\Z\not\hookrightarrow V\), recovering
\cite[Theorem~1.5]{BSD}.

By \cite[Theorem~A]{BDPR} and the Muller--Schupp theorem
\cite{Dun,MS83}, the equivalence in Corollary~\ref{cor:ends} says
that \(A*B\) is a context-free transition group if and only if both
factors have context-free word problem.

\subsection*{Acknowledgements}
We used GPT-6.2 via ChatGPT Edu (OpenAI) to search the literature, to draft and
revise the English text and to help develop and check parts of the
proofs, including the compactness and limit arguments in
Lemmas~\ref{lem:compress} and~\ref{lem:fibre}. We take full responsibility
for the paper.

\end{document}